\documentclass[a4paper,11pt]{article}

\usepackage{xcolor}

\usepackage[english]{babel}
\usepackage{amsthm}
\usepackage{amsmath}
\usepackage{amssymb}
\usepackage{mathrsfs}
\usepackage[mathscr]{eucal}
\usepackage{textcomp}
\usepackage{setspace}
\usepackage{graphicx}
\usepackage{mathtools}
\usepackage{geometry}
\usepackage{float}
\usepackage{emptypage}
\usepackage{commath}
\usepackage{titlesec}
\usepackage[shortlabels]{enumitem}
\usepackage{verbatim}
\usepackage{orcidlink}
\usepackage{authblk}
\usepackage{booktabs,tabularx}
\usepackage{soul}

\usepackage{csquotes}
\usepackage[backend=biber,
    style=alphabetic,
    citestyle=alphabetic,
    sorting=nyt, 
    url=false,
    eprint=false,
    isbn=false,
    maxnames=6,
    abbreviate=true,
    giveninits=true]{biblatex}
\usepackage{xurl} 
\usepackage{hyperref}
\AtEveryBibitem{%
  \clearfield{note}%
}

\usepackage{zref-clever}
\zcRefTypeSetup{assumption}{
Name-sg = Assumption ,
name-sg = assumption ,
Name-pl = Assumptions ,
name-pl = assumptions ,
}
\AddToHook{env/thm/begin}{\zcsetup{countertype = {thm = theorem}}}
\AddToHook{env/prop/begin}{\zcsetup{countertype = {thm = proposition}}}
\AddToHook{env/lemma/begin}{\zcsetup{countertype = {thm = lemma}}}
\AddToHook{env/cor/begin}{\zcsetup{countertype = {thm = corollary}}}
\AddToHook{env/ass/begin}{\zcsetup{countertype = {thm = assumption}}}
\AddToHook{env/definition/begin}{\zcsetup{countertype = {thm = definition}}}
\AddToHook{env/remark/begin}{\zcsetup{countertype = {thm = remark}}}
\zcsetup{cap = true}

\theoremstyle{plain}
\newtheorem{thm}{Theorem}[section]  

\newtheorem{lemma}[thm]{Lemma}

\theoremstyle{definition}
\newtheorem{definition}[thm]{Definition}

\theoremstyle{remark}
\newtheorem{remark}[thm]{Remark}

\newcommand{\RR}{\mathbb{R}}
\newcommand{\NN}{\mathbb{N}}
\newcommand{\dx}{\,\ensuremath{\mathrm{d}}x}
\newcommand{\dy}{\,\ensuremath{\mathrm{d}}y}
\newcommand{\ds}{\,\ensuremath{\mathrm{d}}s}
\newcommand{\dt}{\,\ensuremath{\mathrm{d}}t}

\newcommand{\difft}{\frac{\text{d}}{\text{d}t}}

\newcommand{\fa}{\fr_{\varepsilon}}
\newcommand{\fr}{f^R}
\newcommand{\hr}{h^R}
\newcommand{\gr}{g^R}

\begin{document}

\begin{center}
		
    {\Large \bf Well-posedness of a degenerate Fokker--Planck-type system\\[2mm] on the half-line modeling muscular dystrophies}

    \vskip0.5cm
    
    {\large\textsc{Giulia Cavalleri\orcidlink{0009-0006-4154-9659}$^1$}} \\
    {\normalsize e-mail: \texttt{giulia.cavalleri@wias-berlin.de}} \\
    \vskip0.35cm

    {\large\textsc{Pierluigi Colli\orcidlink{0000-0002-7921-5041}$^{2,3}$}} \\
    {\normalsize e-mail: \texttt{pierluigi.colli@unipv.it}} \\
    \vskip0.35cm

    {\large\textsc{Elisabetta Rocca\orcidlink{0000-0002-9930-907X}$^{2,3}$}} \\
    {\normalsize e-mail: \texttt{elisabetta.rocca@unipv.it}} \\
    \vskip0.35cm

    {\large\textsc{Mattia Zanella\orcidlink{0000-0001-8456-5866}$^{2}$}} \\
    {\normalsize e-mail: \texttt{mattia.zanella@unipv.it}} \\
    \vskip0.35cm

    {\footnotesize $^1$Weierstrass Institute,  Anton-Wilhelm-Amo-Str. 39, 10117 Berlin, Germany }
    \vskip0.1cm
  
    {\footnotesize $^2$Department of Mathematics ``F. Casorati'', via Ferrata 5, University of Pavia, 27100 Pavia, Italy}
    \vskip0.1cm
    
    {\footnotesize$^3$Research Associate at the IMATI -- C.N.R. Pavia, via Ferrata 5, 27100 Pavia, Italy}
    \vskip0.5cm
		
\end{center}

\begin{abstract}
    We study the well-posedness of a mean-field model introduced in [\textit{Stud. Appl. Math.} 157.4 (2026), Paper No. e70316] by T. Lorenzi, H. Tettamanti, and M. Zanella to describe the statistical distribution, over a cohort of patients, of the densities of four cell populations involved in the progression of muscular dystrophies.
The PDE system consists of four Fokker--Planck-type equations on the half-line, with no-flux boundary conditions and diffusion coefficients degenerating quadratically at the origin, nonlinearly and nonlocally coupled through the first moments of the solutions. As a first step, we analyze the underlying linear degenerate Fokker--Planck equation with time-dependent coefficients in an $L^2$ framework. We prove existence of weak solutions by a double approximation procedure, and uniqueness by working with the spatial primitive of the solution in a weighted Lebesgue space, since standard energy arguments are not available due to low regularity. We also show that nonnegativity, boundedness, mass, and finiteness of moments of the initial datum are propagated in time, and that the moments solve an explicit ODE system. Building on these results, we prove that the nonlinear system, also with time-dependent coefficients modeling possible therapies, admits a unique weak solution, whose first moments and variances satisfy a closed system of ordinary differential equations in accordance with the literature. 
\end{abstract}

\section{Introduction}
Muscular dystrophies are a highly heterogeneous family of degenerative neuromuscular disorders. They are characterized by the progressive degradation of skeletal muscle tissue, with consequent weakness and reduced mobility \cite{MercMu,emery2}. 
Among them, Duchenne and Becker muscular dystrophies \cite{emery,DGTMA} are two of the most common forms and present similar characteristics: in both cases, the disease is caused by mutations in the gene encoding dystrophin---a protein contained in the muscle fibers---whose production is compromised. As a consequence, muscles are fragile and therefore constantly damaged by ordinary movement. The continuous recurrence of damage causes inflammation and keeps the immune system engaged. Thus, dystrophic tissue is infiltrated by several populations of immune cells, including macrophages and cytotoxic T lymphocytes \cite{TVMTF}. Macrophages are the first immune cells to reach the damaged tissue: they clear the cellular debris, promote regeneration, and attract cytotoxic T lymphocytes. The latter are supposed to attack only compromised cells, but in dystrophic tissue they also target healthy ones, increasing the damage. The balance between degeneration, caused by mechanical damage and amplified by this immune response, and regeneration, mediated by the clearance of damaged fibers and their replacement with new ones, is therefore crucial for the disease progression and makes the immune response a natural target for new therapies. 
The complexity of these interactions makes mathematical modeling challenging. Several approaches have been proposed, ranging from systems of ordinary differential equations describing the balance between muscle degeneration, regeneration and immune responses, to models accounting for the spatial organization of muscle tissue and local cellular interactions \cite{DAC,Jarrah,HCG}. Despite these advances, many questions remain open, including the identification of model parameters from clinical and experimental data, and the description of the heterogeneity in disease progression across patients. Indeed, most mechanistic models describe the cellular dynamics within a single patient, and do not account for its variability across a population of patients.
However, the distribution of a trait can help explain how individual variability shapes population dynamics. Examples in mathematical biology and medicine include the selection of phenotypes  \cite{desvillettes,lorenzi,MirrahimiPerthame2015}, the influence of dispersal traits on the spread of an invasive species \cite{BouinHendersonRyzhik2017}, and the selection of drug-resistant cells during chemotherapy \cite{PoucholClairambaultLorzTrelat2018}. When the state of an individual undergoes random fluctuations, Fokker--Planck equations describe how its probability distribution evolves, as in models of neuronal activity \cite{CarrilloRouxSolem2025} or in population genetics \cite{chalub}. 
In the present setting, Fokker--Planck equations describe how the density of each type of muscle and immune cells is distributed across a cohort of patients, a viewpoint that is also supported by the increasing availability of large clinical datasets.

\paragraph{The model.}
In this paper, we focus on the analytical study of the mean-field model recently introduced in \cite{Lorenzi_Tettamanti_Zanella_25}. More precisely, we consider 
\begin{itemize}
    \item normal cells $N$,
    \item damaged cells $D$,
    \item macrophages $M$,
    \item cytotoxic T lymphocytes $C$.
\end{itemize}
For each $J \in \{N, D, M, C\}$  we define $f_J(t,x) \dx$ as the fraction of patients in the cohort whose density of cells of type $J$ lies in $[x,x+dx]$ at time $t \ge 0$. Moreover, for every $t \geq 0$, each $f_J(t,\cdot)$ is a probability density on the half-line, i.e.,
\begin{equation}\label{eq:unit_mass}
	f_J(t,x) \ge 0, \qquad \int_0^{+\infty} f_J(t,x) \dx = 1,
\end{equation}
and, for every integer $j \geq 0$, we denote by
\begin{equation}\label{eq:mean_def}
	m_J^{(j)}(t) \coloneqq \int_0^{+\infty} x^j f_J(t,x) \dx, 
\end{equation}
the $j$-th moments of $f_J(t,\cdot)$, whenever these integrals are finite. In particular, $m_J^{(0)}(t) = 1$ by \eqref{eq:unit_mass}, and the first moment $m_J^{(1)}(t)$
is the mean density of cells of type $J$ in the cohort at time $t$. The Fokker--Planck-type PDE system proposed in \cite{Lorenzi_Tettamanti_Zanella_25} to rule the evolution of $\{f_J\}_J$ is the following:
\begin{subequations} \label{eq:MFo}
    \begin{align}
        &\begin{aligned}
            \dfrac{\partial}{\partial t} f_N(t,x) &= \dfrac{\partial}{\partial x}  \bigg[ \left((\beta_N + \sigma_N^2) m_C^{(1)}(t) x - \beta_D m_M^{(1)}(t)m_D^{(1)}(t) \right)f_N(t,x) \bigg]\\
            &\quad + \dfrac{\partial}{\partial x}  \bigg[\dfrac{\sigma_N^2}{2}m_C^{(1)}(t) x^2 \dfrac{\partial}{\partial x}f_N(t,x)\bigg],
        \end{aligned}\\
        &\begin{aligned}
            \dfrac{\partial}{\partial t} f_D(t,x) &=\dfrac{\partial}{\partial x} \bigg[ \left((\beta_D + \sigma^2_D) m_M^{(1)}(t) x - \beta_N m_N^{(1)}(t) m_C^{(1)}(t)\right) f_D(t,x)\bigg]\\
            &\quad + \dfrac{\partial}{\partial x} \bigg[ \dfrac{\sigma_D^2}{2}m_M^{(1)}(t)x^2 \dfrac{\partial}{\partial x} f_D(t,x)\bigg], 
        \end{aligned}\\
        &\dfrac{\partial}{\partial t} f_M(t,x) = \dfrac{\partial}{\partial x} \bigg[ \left( (\beta_M + \sigma^2_M)x - \gamma_M m_D^{(1)}(t)\right)f_M(t,x)+\dfrac{\sigma_M^2}{2}x^2\dfrac{\partial}{\partial x}f_M(t,x)\bigg], \\
        &\dfrac{\partial}{\partial t} f_C(t,x) =\dfrac{\partial}{\partial x}\bigg[ \left((\beta_C + \sigma^2_C) x - \gamma_C m_M^{(1)}(t)\right)f_C(t,x)+ \dfrac{\sigma_C^2}{2}x^2\dfrac{\partial}{\partial x}f_C(t,x)\bigg],
    \end{align}
\end{subequations}
posed in $(0,T) \times (0,+\infty)$, where the meaning of the coefficients $\beta_J, \sigma_J^2, \gamma_J$ is explained in \zcref{tab:fp-muscular-dystrophies}. It is coupled with the no-flux boundary conditions
\begin{subequations} \label{eq:MFoBCs}
    \small
    \begin{align}
        \left((\beta_N + \sigma_N^2) m_C^{(1)}(t) x - \beta_D m_M^{(1)}(t)m_D^{(1)}(t) \right)f_N(t,x)  + \dfrac{\sigma_N^2}{2}m_C^{(1)}(t) x^2 \dfrac{\partial}{\partial x}f_N(t,x)\Big|_{x= 0} = 0,\\
        \left((\beta_D + \sigma^2_D) m_M^{(1)}(t) x - \beta_N m_N^{(1)}(t) m_C^{(1)}(t)\right) f_D(t,x)+ \dfrac{\sigma_D^2}{2}m_M^{(1)}(t)x^2 \dfrac{\partial}{\partial x} f_D(t,x) \Big|_{x= 0} = 0, \\
         \left( (\beta_M + \sigma^2_M)x - \gamma_M m_D^{(1)}(t)\right)f_M(t,x)+\dfrac{\sigma_M^2}{2}x^2\dfrac{\partial}{\partial x}f_M(t,x)\Big|_{x= 0} = 0, \\
        \left((\beta_C + \sigma^2_C) x - \gamma_C m_M^{(1)}(t)\right)f_C(t,x)+ \dfrac{\sigma_C^2}{2}x^2\dfrac{\partial}{\partial x}f_C(t,x)\Big|_{x= 0} = 0,
    \end{align}
\end{subequations}
 ensuring that the total mass is preserved, and the initial conditions
\begin{equation}\label{eq:MFoIC}
    f_N(0,\cdot) = f_{N,0}, \quad f_D(0,\cdot) = f_{D,0}, \quad f_M(0,\cdot) = f_{M,0}, \quad f_C(0,\cdot) = f_{C,0}.
\end{equation}

\begin{table}[htbp]
\centering
\caption{Relevant quantities and coefficients of the model. }
\label{tab:fp-muscular-dystrophies}
\begin{tabularx}{\linewidth}{@{}l X@{}}
\toprule
Quantity & Meaning \\
\midrule
$\beta_N$
 & Interaction rate coefficient between normal muscle cells and cytotoxic T lymphocytes. \\
$\beta_D$
 & Interaction rate coefficient between damaged cells and macrophages for macrophage-mediated clearance. \\
$\beta_M$
 & Decay rate of the population of macrophages. \\
 $\beta_C$ & Decay rate of the population of cytotoxic T lymphocytes.
   \\
$\gamma_M$
 & Coefficient governing macrophage recruitment in response to muscle
   damage. The recruitment is proportional
   to the mean density of damaged muscle cells. \\
$\gamma_C$
 & Coefficient governing cytotoxic T-lymphocyte recruitment in response
   to macrophages. The recruitment rate is proportional
   to the mean macrophage density. \\
\addlinespace
$\sigma_N^2,\ \sigma_D^2$
 & Intensities of random fluctuations in normal and damaged muscle-cell
   densities. The corresponding diffusion coefficients scale with
   $m_C$ and $m_M$, respectively. \\
$\sigma_M^2,\ \sigma_C^2$
 & Intensities of random fluctuations associated with homeostatic
   regulation of macrophage and cytotoxic T-lymphocyte densities,
   respectively. \\
\bottomrule
\end{tabularx}
\end{table}

\noindent Compared to the system originally introduced, here \eqref{eq:MFo} is written in the divergence form---which is analytically more convenient---and follows directly from the identity $\partial_x\big(x^{2} f_J\big) = 2x f_J + x^{2} \partial_x f_J$.
 As shown formally in \cite{Lorenzi_Tettamanti_Zanella_25}, the first moments $\{m_J^{(1)}\}_J$ are expected to satisfy the ODE system 
\begin{subequations}\label{eq:mean_NDMC}
    \begin{align}
        \difft m_N^{(1)}(t) =& -\beta_N m_N^{(1)}(t) m_C^{(1)}(t)  + \beta_D m_M^{(1)}(t) m_D^{(1)}(t), \label{eq:mean_N}\\
        \difft m_D^{(1)}(t) =& -\beta_D m_D^{(1)}(t) m_M^{(1)}(t)  + \beta_N m_N^{(1)}(t) m_C^{(1)}(t), \label{eq:mean_D}\\
        \difft m_M^{(1)}(t) =& -\beta_M m_M^{(1)}(t) + \gamma_M m_D^{(1)}(t), \label{eq:mean_M}\\
        \difft m_C^{(1)}(t) =& -\beta_C m_C^{(1)}(t)  + \gamma_C m_M^{(1)}(t) \label{eq:mean_C}
    \end{align}
\end{subequations}
together with the initial conditions
\begin{equation}\label{eq:mean_NDMC_IC}
    m_N^{(1)}(0) = m_{N,0}^{(1)}, \quad m_D^{(1)}(0) = m_{D,0}^{(1)}, \quad m_M^{(1)}(0) = m_{M,0}^{(1)}, \quad m_C^{(1)}(0) = m_{C,0}^{(1)}, 
\end{equation}
with $m_{J,0}^{(1)}$ defined as \eqref{eq:mean_def}, written for $f_{J,0}$ instead of $f_J$. This can be formally verified by multiplying the equations \eqref{eq:MFo} by $x$ and using \eqref{eq:MFoIC}, and then integrating in the variable $x$ over the interval $(0,+\infty)$, exploiting the boundary conditions \eqref{eq:MFoBCs} to integrate by parts in $x$ and the unit mass property \eqref{eq:unit_mass}. However, a precise and detailed derivation of the moment system will be given in the sequel (see \zcref{lemma:add_prop} and \zcref{thm:wellposedness_full}). As observed in \cite{Lorenzi_Tettamanti_Zanella_25}, under the simplifying assumptions of the mean-field model \eqref{eq:MFo}, system \eqref{eq:mean_NDMC}
is consistent with the compartmental model proposed in \cite{DAC}. The mean-field formulation also allows one to derive evolution equations for
higher-order moments, and thus to describe how the
variability in cell density across patients evolves over time. Precisely, the variances 
\begin{equation*}
    V_J(t) \coloneqq m_J^{(2)}(t)-\big(m_J^{(1)}(t)\big)^2 = \int_0^{+\infty}\big(x-m_J^{(1)}(t)\big)^2f_J(t,x)\dx,
\end{equation*}
for $J \in \{N, D, M, C\}$ are expected to solve the ODE Cauchy problem
\begin{subequations} \label{eq:var_NDMC}
    \begin{align}
        \difft V_N(t) &= -\big(2\beta_N - \sigma_N^2\big)\, m_C^{(1)}(t)\, V_N(t) + \sigma_N^2\, m_C^{(1)}(t) \big(m_N^{(1)}(t)\big)^2, \\
        \difft V_D(t) &= -\big(2\beta_D - \sigma_D^2\big)\, m_M^{(1)}(t)\, V_D(t) + \sigma_D^2\, m_M^{(1)}(t) \big(m_D^{(1)}(t)\big)^2, \\
        \difft V_M(t) &= -\big(2\beta_M - \sigma_M^2\big)\, V_M(t) + \sigma_M^2 \big(m_M^{(1)}(t)\big)^2, \\
        \difft V_C(t) &= -\big(2\beta_C - \sigma_C^2\big)\, V_C(t) + \sigma_C^2 \big(m_C^{(1)}(t)\big)^2,
    \end{align}
\end{subequations}
with the initial conditions
\begin{equation} \label{eq:var_NDMC_IC}
    V_J(0) = m_{J,0}^{(2)}-(m_{J,0}^{(1)})^2. 
\end{equation}
Again, this can be formally verified by multiplying equations \eqref{eq:MFo} by $\big(x - m_J^{(1)}\big)^2$, using \eqref{eq:MFoIC}, and then integrating in the variable $x$ over the interval $(0,+\infty)$. The details are developed in the proof of \zcref{lemma:var}, to which we refer the reader.

\paragraph{Main results and plan of the paper.}
Our main goal is to rigorously prove that the nonlinear initial-boundary value problem \eqref{eq:MFo}--\eqref{eq:MFoIC} admits a unique weak solution whose first moments satisfy \eqref{eq:mean_NDMC}--\eqref{eq:mean_NDMC_IC} and whose variances satisfy \eqref{eq:var_NDMC}--\eqref{eq:var_NDMC_IC}.
This is non-trivial mainly for three reasons: 
\begin{itemize}
    \item the diffusion coefficients degenerate quadratically at $x = 0$, where no-flux conditions are imposed;
    \item the unbounded domain and the coefficients $x$, $x^2$ require weighted estimates and care with boundary terms at $+\infty$; 
    \item the equations are coupled through their first moments, establishing nonlocal and nonlinear dependences.
\end{itemize}
Notice that the first two items lead to a quite weak notion of solution, which in turn implies that the solution is not an admissible test function (see \zcref{definition:weak_sol, remark:test_functions}).
To reach our purpose, in \zcref{sec:linear_fp} we will study the underlying linear Fokker--Planck equation with no-flux boundary conditions 
\begin{subequations}\label{eq:fp}
    \begin{align}
        & \partial_t f = \partial_x \Big[ (\zeta(t)x - \alpha(t))f + \gamma(t)x^2 \partial_x f \Big]
        &&\text{in } (0,T)\times(0,+\infty), \label{eq:fp_eq}\\
        & (\zeta(t)x - \alpha(t))f + \gamma(t)x^2 \partial_x f \Big|_{x=0} = 0  
        &&\text{in } (0,T), \label{eq:fp_bc}\\
        &f(0,\cdot) = f_0 
        &&\text{in } (0,+\infty), \label{eq:fp_ic}
    \end{align}
\end{subequations}
and the related ODE Cauchy problems satisfied by the $j$-th moments $m^{(j)}(t)$ of $f(t,\cdot)$ (defined as in \eqref{eq:mean_def}, with $f_J$ replaced by $f$)
\begin{subequations}\label{eq:ode_moments}
    \begin{align}
        \frac{\mathrm{d}}{\mathrm{d}t} m^{(j)} &= j \, \alpha(t) \, m^{(j-1)} + j \big( (j+1) \gamma(t) - \zeta(t) \big) m^{(j)},  \label{eq:ode_main_eq}\\
        m^{(j)}(0) &= m_0^{(j)}, \label{eq:ode_main_ic}
    \end{align}
\end{subequations}
for every $j=0,\dots, k$, when the initial datum $f_0$ has finite moments $m_0^{(j)}$ up to order $k$. Notice that for $j=0$, the right-hand side of \eqref{eq:ode_main_eq} vanishes, thus, the initial mass is preserved throughout the evolution.
Despite being linear, problem \eqref{eq:fp} still exhibits the first two difficulties listed above for the nonlinear counterpart, as well as the consequent low regularity for the solutions. In the literature, an equation similar to \eqref{eq:fp_eq} is studied in \cite{Feller_51}.
Besides the use of constant coefficients and of a different notion of solution (Feller's solutions are, unlike ours,
smooth in $(0,T)\times(0,+\infty)$), the main difference with our setting is that the diffusion
coefficient vanishes linearly at $x=0$, instead of quadratically. As Feller points out, his method depends essentially on the linearity of the coefficients, and therefore does not extend to our case. 
Another closely related paper is \cite{Lebris_Lions_08}, where the authors establish well-posedness for Fokker--Planck
equations with irregular coefficients on the whole space $\RR^N$ in a class of $L^{\infty} \cap L^p$ solutions for $p=1,2$. Their result does not apply directly to the half-line problem with no-flux boundary conditions and possibly unbounded solutions, and the proof strategy for uniqueness we employ differs completely (see \zcref{remark:uniqueness}). $L^p$-solutions (with $1 \leq p \leq \infty$) have later been obtained in \cite{WeiLiu2013} on the whole space, under a structural assumption that allows the diffusion matrix to depend only on variables along which no diffusion occurs, which excludes \eqref{eq:fp}. Further results for Fokker--Planck equations with irregular and possibly degenerate coefficients include quantitative stability estimates with respect to the coefficients \cite{LI2019125}. More generally, convergence to equilibrium is typically studied through functional inequalities (see, e.g., \cite{MR1842428,BOLLEY2010449}).
For constant coefficients satisfying $\alpha = (\zeta - 2\gamma)\, m^{(1)}_0$ (so that, for probability densities, the first moment is conserved), problem \eqref{eq:fp} reduces to the Fokker--Planck equation for wealth distribution derived in \cite{Cordier_Pareschi_Toscani_05}, where the existence of a weak solution, in the class of probability densities with finite moments of order bigger than two, is obtained as the limit of a kinetic model. Uniqueness of probability solutions with bounded
moments up to order three, for a restricted range of the parameters, was later derived in \cite{Torregrossa_Toscani_18}, by showing that a distance between two solutions, defined through their Fourier transforms, does not increase in time. To the best of the authors'
knowledge, the well-posedness of \eqref{eq:fp} in an $L^2$ framework, with time-dependent coefficients and without sign or moment assumptions on the initial datum, is still open, and of independent interest.
Building on the well-posedness of \eqref{eq:fp}, \zcref{sec:nonlinear_fp} is devoted to the study of the whole system \eqref{eq:MFo}. The main idea is that both the coupling between the equations and the nonlinearity enter only through the first moments $m_J^{(1)}$. Thus, we first show that, for every weak solution, these moments are uniquely determined by the ODE system \eqref{eq:mean_NDMC}--\eqref{eq:mean_NDMC_IC}. Once the moments are known, the system decouples into four linear problems of the type \eqref{eq:fp}, to which the results of \zcref{sec:linear_fp} apply.
Moreover, since the linear theory only requires coefficients that are bounded in time, we also allow the coefficients in \zcref{tab:fp-muscular-dystrophies} to depend on time (see \ref{hyp:MFo_constants}). In this way, our analysis includes both the original system of \cite{Lorenzi_Tettamanti_Zanella_25}, where they are constant, and the modification proposed in \cite[Sect.~5]{Lorenzi_Tettamanti_Zanella_25} to model the action of a therapy, with a constant parameter $\nu \geq 0$, which our analysis allows to depend on time. Finally, \zcref{sec:conclusions} discusses possible future directions and open questions.

\section{A linear degenerate Fokker--Planck equation on the half-line} \label{sec:linear_fp}

In this section, we are going to study the initial-boundary value problem \eqref{eq:fp}. The main hypotheses which will hold throughout are the following:
\begin{enumerate}[label=\rm{(H\arabic*)}]
    \item \label{hyp:f0} 
    the initial datum satisfies
    \begin{equation*}
        f_0 \in L^2(0,+\infty), 
    \end{equation*}
    \item \label{hyp:coeff} 
    the coefficients $\alpha, \zeta, \gamma$ belong to $L^\infty(0,T)$ with
    \begin{equation*}
        \alpha(t) \geq 0, \qquad \gamma(t) \geq \underline{\gamma} > 0
    \end{equation*}
    for a.e. $t \in (0,T)$.
\end{enumerate}
Throughout, for $s \in \RR$ we denote by $s^+ \coloneqq \max\{s,0\}$ and $s^- \coloneqq \max\{-s,0\}$ its positive and negative parts, so that $s = s^+ - s^-$; the same notation is used pointwise for functions.\\

\noindent First of all, we introduce our definition of a weak solution.

\begin{definition}[Weak solution]\label{definition:weak_sol}
    A function $f$ with the regularity
    \begin{equation*}
      f \in L^{\infty}(0,T;L^2(0,+\infty)), \qquad x \partial_x f \in L^2(0,T;L^2(0,+\infty))
    \end{equation*}
    is said to be a \emph{weak solution} of \eqref{eq:fp} if, for every test function $\varphi \in C^{\infty}_c([0,T) \times [0,+\infty))$, the following identity holds:
    \begin{equation}\label{eq:main_eq_weak}
      \begin{split}
            &-\int_0^T \int_0^{+\infty} f \partial_t \varphi\dx\dt
            + \int_0^T \int_0^{+\infty} 
            \Big[ (\zeta(t)x - \alpha(t))f + \gamma(t)x^2 \partial_x f \Big]
             \partial_x \varphi\dx\dt\\
            &\quad = \int_0^{+\infty} f_0 \varphi(0,\cdot)\dx.
      \end{split}
    \end{equation}
\end{definition}

\begin{remark} \label{remark:test_functions}
    By a density argument, it is possible to consider test functions $\varphi \in H^1(0,T; H^1(0,+\infty))$ such that $\varphi(T, \cdot) \equiv 0$ and such that the support of $\varphi(t, \cdot)$ is contained in a compact set $K \subset \subset [0,+\infty)$ for a.e. $t \in (0,T)$. In particular, notice that $f$ is not an admissible test function.
\end{remark}

\begin{thm}[Well-posedness]\label{thm:wellposedness}
    Assume that the hypotheses \ref{hyp:f0}--\ref{hyp:coeff} hold. Then, the initial-boundary value problem \eqref{eq:fp} admits a unique weak solution $f$. Moreover, $f$
    satisfies:
    \begin{equation}\label{eq:energy_ineq}
        \norm{f}_{L^{\infty}(0,T; L^2(0,+\infty))}^2 + 2 \underline{\gamma} \norm{x \partial_xf}_{L^2(0,T; L^2(0,+\infty))}^2 \leq 2\norm{f_0}_{L^2(0,+\infty)}^2 e^{\int_0^T \zeta^+(s) \ds}.
    \end{equation}
\end{thm}

\begin{remark}

    By linearity and uniqueness, if $f_1$ and $f_2$ are the weak solutions of \eqref{eq:fp} with
    initial data $f_{1,0}, f_{2,0} \in L^2(0,+\infty)$ and the same coefficients, then $f_1-f_2$ is the weak
    solution with initial datum $f_{1,0}-f_{2,0}$, and \eqref{eq:energy_ineq} gives the following continuous dependence inequality
    \belowdisplayskip=0pt  \belowdisplayshortskip=0pt 
    \begin{equation*}
        \begin{split}
            &\norm{f_1-f_2}_{L^{\infty}(0,T; L^2(0,+\infty))}^2 + 2 \underline{\gamma} \norm{x \partial_x(f_1-f_2)}_{L^2(0,T; L^2(0,+\infty))}^2\\
            &\quad \leq 2\norm{f_{1,0}-f_{2,0}}_{L^2(0,+\infty)}^2 e^{\int_0^T \zeta^+(s) \ds}.
        \end{split}
    \end{equation*}
\end{remark}

\begin{remark}
    To prove uniqueness of the weak solution, we only need \ref{hyp:f0} and $\zeta, \alpha, \gamma \in L^{\infty}(0,T)$, $\gamma \geq 0$, but not the sign hypothesis on $\alpha$. However, $\alpha \ge 0$ is crucial in the main a priori estimate in the existence proof (see \zcref{subsec:linear_existence}) to get rid of a boundary term originating from the drift.
\end{remark}

\begin{remark}\label{remark:uniqueness}
    Despite the linearity of \eqref{eq:main_eq_weak}, proving uniqueness of the weak solution is not trivial, due to the low regularity of $f$ required in \zcref{definition:weak_sol}. More explicitly, $f$ cannot be used as a test function mainly because it lacks time regularity (cf. \zcref{remark:test_functions}). Thus, the classical strategy of testing with $f$ and obtaining a Lipschitz-continuous dependence estimate via the Gronwall inequality does not apply here.  One way to overcome this issue could be to regularize equation \eqref{eq:fp_eq} by convolution, use as a test function the regularized convolved solution multiplied by a cut-off function, and then pass to the limit both in the convolution and cut-off parameters. This is what Le Bris and Lions do in their well-known paper \cite{Lebris_Lions_08}. 
    Instead, we employ a completely different approach: the main idea of our proof is to work with a spatial primitive of $f$ instead of $f$ itself (cf.~\cite[Sect.~5.1]{Lebris_Lions_08}), and then to use weighted Lebesgue spaces instead of standard ones to gain integrability at $+\infty$. 
\end{remark}

\noindent Assuming that the initial datum $f_0$ enjoys certain additional properties, we can prove that the weak solution of the system \eqref{eq:fp} inherits them.

\begin{lemma}\label{lemma:add_prop}
    Let hypotheses \ref{hyp:f0}--\ref{hyp:coeff} be satisfied, and let $f$ be the weak solution of the linear initial-boundary value problem \eqref{eq:fp}.
    \begin{itemize}
        \item (Nonnegativity) If $f_0 \geq 0$, then $f \geq 0$ almost everywhere.
        \item (Boundedness) If $f_0 \in L^{\infty}(0,+\infty)$, then $f \in L^{\infty}((0,T)\times(0,+\infty))$ with
        \begin{equation} \label{eq:bound_est}
            |f(t,x)| \leq \norm{f_0}_{L^{\infty}(0,+\infty)} e^{\int_0^t \zeta^+(s) \ds}
        \end{equation}
        for a.e. $(t,x) \in (0,T)\times(0,+\infty)$.
        \item (Mass conservation) If $f_0 \in L^1(0,+\infty)$, then $f \in L^{\infty}(0,T; L^1(0,+\infty))$ with
        \begin{equation}\label{eq:mass_cons}
            \norm{f}_{L^{\infty}(0,T;L^1(0,+\infty))} \leq \norm{f_0}_{L^1(0,+\infty)}, \qquad \int_0^{+\infty} f(t,x) \dx = m_0^{(0)}
        \end{equation}
        for a.e. $t \in (0,T)$.
        \item (Moments) Let $k \geq 1$ be an integer and assume that $x^k f_0 \in L^1(0,+\infty)$. Then $x^j f \in L^{\infty}(0,T;L^1(0,+\infty))$ for every $j=0, \dots, k$. Moreover, for every $j = 1, \dots, k$, the $j$-th moment $m^{(j)}$ belongs to $W^{1,\infty}(0,T)$ and satisfies the ODE Cauchy problem \eqref{eq:ode_moments}.
    \end{itemize} 
\end{lemma}

\subsection{Proof of \zcref{thm:wellposedness}}

First of all, we prove the existence of a weak solution satisfying the energy inequality \eqref{eq:energy_ineq}. Secondly, we show that the solution is unique.

\subsubsection{Existence of weak solutions} \label{subsec:linear_existence}

We employ a double approximation procedure, truncating in $[0,R]$ and regularizing the degenerate second-order term with $\varepsilon$, then we pass to the limit separately, first in $\varepsilon \to 0^+$, and then in $R \to +\infty$. Explicitly, the approximated PDE system we consider is the following:
\begin{subequations}\label{eq:approx}
    \begin{align}
        & \partial_t f = \partial_x \Big[ (\zeta(t)x - \alpha(t))f + \gamma(t)(x^2 + \varepsilon) \partial_x f \Big]
        &&\text{in } (0,T)\times(0,R), \label{eq:approx_eq}\\
        & (\zeta(t)x - \alpha(t))f(t,\cdot) + \gamma(t) (x^2 + \varepsilon) \partial_x f(t,\cdot) \Big|_{x=0} = 0  
        &&\text{in } (0,T), \label{eq:approx_bc_0}\\
        &\begin{aligned}
            &(\zeta(t)x - \alpha(t))f(t,\cdot) + \gamma(t) (x^2 + \varepsilon) \partial_x f(t,\cdot) \Big|_{x=R}\\
            &\quad = -(\zeta(t)R - \alpha(t))^-f(t,R)
        \end{aligned}
        &&\text{in } (0,T), \label{eq:approx_bc_R}\\
        &f(0,\cdot) = f_0
        &&\text{in } (0,R)\label{eq:approx_ic}.
    \end{align}
\end{subequations}
Notice that at $x=R$ we impose a Robin-type boundary condition, which reduces to the no-flux condition whenever $\zeta(t)R - \alpha(t) \geq 0$. As will be clear throughout the proof, this term is needed at the approximate level so that some boundary terms are nonpositive and can be dropped in the a priori estimates. Moreover, it will disappear in the limit as $R \to +\infty$.
\begin{definition}[Approximated weak solution]\label{definition:approx}
    A function $\fr_{\varepsilon}$ with the regularity
    \begin{equation*}
       \fa \in H^1(0,T; H^1(0,R)^*) \cap C^0([0,T];L^2(0,R)) \cap L^2(0,T; H^1(0,R))
    \end{equation*}
    is said to be a \emph{weak solution} of \eqref{eq:approx} if, for every test function $\varphi \in H^1(0,R)$ and for a.e. $t \in (0,T)$, the following identity holds:
    \begin{equation} \label{eq:approx_eq_weak}
      \begin{split}
            & \langle \partial_t \fa, \varphi \rangle
            + \int_0^R \Big[ (\zeta(t)x - \alpha(t))\fa + \gamma(t) (x^2 + \varepsilon) \partial_x \fa \Big] \partial_x \varphi\dx\\
             &\quad = -(\zeta(t)R - \alpha(t))^- \fa(t,R) \varphi(R),
      \end{split}
    \end{equation}
    and the initial condition \eqref{eq:approx_ic} is satisfied a.e. in $(0, R)$.
\end{definition}

\noindent Notice that, by the continuity of the trace operator $\text{Tr} \colon L^2(0,T;H^1(0,R)) \to L^2(0,T)$, $\text{Tr} (u)= u(R)$, the boundary term at $R$ on the right-hand side of \eqref{eq:approx_eq_weak} makes sense. 
By standard parabolic results, the linear non-degenerate parabolic problem under analysis is well-posed according to \zcref{definition:approx} (see, e.g., \cite{Dautray_Lions_92_vol5}). In the following, we prove a priori estimates that give us the compactness needed to pass to the limit in the system \eqref{eq:approx}.

\paragraph{Main a priori estimate.} We take as test function $\varphi = \fa$, leading to:
{\allowdisplaybreaks%
\begin{align*}
    &\frac{1}{2}\difft\int_0^R |\fa|^2 \dx 
    + \gamma(t) \int_0^R (x^2 + \varepsilon) |\partial_x \fa|^2 \dx\\
    &\quad = -\int_0^R (\zeta(t)x - \alpha(t))\fa\partial_x \fa \dx -(\zeta(t)R - \alpha(t))^- |\fa(t,R)|^2\\
    &\quad = -\frac{1}{2} \int_0^R (\zeta(t)x - \alpha(t)) \partial_x |\fa|^2 \dx -(\zeta(t)R - \alpha(t))^- |\fa(t,R)|^2\\ 
    &\quad = -\frac{1}{2} \Big[(\zeta(t)x - \alpha(t)) |\fa|^2\Big]^R_0 + \frac{\zeta(t)}{2}\int_0^R |\fa|^2\dx -(\zeta(t)R - \alpha(t))^- |\fa(t,R)|^2\\
    &\quad = -\frac{1}{2} \Big(|\alpha(t)-\zeta(t)R| |\fa(t,R)|^2 + \alpha(t) |\fa(t,0)|^2\Big)+ \frac{\zeta(t)}{2}\int_0^R|\fa|^2 \dx\\
    & \quad \leq \frac{\zeta^+(t)}{2}\int_0^R|\fa|^2 \dx
\end{align*}}%
where we have also integrated by parts with respect to $x$ on the right-hand side. Notice that $\fa \in H^1(0,R) \hookrightarrow C^0([0,R])$, so the evaluation in $x=0,R$ makes sense and in particular $\zeta(t) x |\fa(t,x)|^2$ vanishes at $x=0$. This is exactly the point where we need the boundary term introduced in \eqref{eq:approx_bc_R}, so that 
\begin{equation*}
    \begin{split}
        &-\frac{1}{2} \Big[(\zeta(t)R - \alpha(t)) |\fa(t,R)|^2\Big] -(\zeta(t)R - \alpha(t))^- |\fa(t,R)|^2\\
        &\quad = -\frac{1}{2} |\zeta(t)R - \alpha(t)| |\fa(t,R)|^2 \leq 0,
    \end{split}
\end{equation*}
as well as hypothesis $\alpha \geq 0$ from \ref{hyp:coeff}, so that $- \alpha(t) |\fa(t,0)|^2 \leq 0$.
Exploiting $\gamma \geq \underline{\gamma}> 0$ by hypothesis \ref{hyp:coeff} on the left-hand side and integrating in time over the interval $(0,t)$, we have
\begin{equation*}
    \begin{split}
        &\int_0^R |\fa|^2(t) \dx + 2\underline{\gamma} \int_0^t\int_0^R (x^2 + \varepsilon) |\partial_x \fa|^2 \dx \ds\\
        &\quad \leq \int_0^R |f_0|^2 \dx  +\int_0^t \zeta^+(s)\int_0^R |\fa|^2 \dx \ds. 
    \end{split}
\end{equation*}
After applying the Gronwall lemma, we deduce that, for every $t \in [0,T]$, each of the two terms on the left-hand side is bounded by $\|f_0\|_{L^2(0,+\infty)}^2 e^{\int_0^T \zeta^+(s) \ds}$. Hence, we have
\begin{equation}\label{eq:a_priori_est}
    \begin{split}
        &\|\fa\|_{L^{\infty}(0,T;L^2(0,R))}^2 + 2 \underline{\gamma} \|\sqrt{x^2 + \varepsilon} \, \partial_x \fa \|_{L^2(0,T;L^2(0,R))}^2\\ 
        &\quad \leq  2\|f_0\|_{L^2(0,+\infty)}^2 e^{\int_0^T \zeta^+(s) \ds}.
    \end{split}
\end{equation}
From \eqref{eq:a_priori_est} and the trivial estimate $|\partial_x\fa(t,x)| \leq 2/R |x \partial_x \fa(t,x)|$ which holds on $(0,T) \times (R/2,R)$, we also deduce the following
\begin{equation}\label{eq:a_priori_est_2}
    \|\fa\|_{L^2(0,T;H^1(R/2,R))}^2 \leq C(R)\|f_0\|_{L^2(0,+\infty)}^2 e^{\int_0^T \zeta^+(s) \ds},
\end{equation}
where $C(R) \coloneqq T + 2/(\underline{\gamma} R^2)$.

\paragraph{Passing to the limit as $\varepsilon \to 0^+$.}
We now consider $R$ fixed and pass to the limit as $\varepsilon \to 0^+$. 
From the previous a priori estimates \eqref{eq:a_priori_est}--\eqref{eq:a_priori_est_2} and the Banach--Alaoglu Theorem (see, e.g., \cite{brezis2011}), there exist $\fr, \hr, \gr$ with the regularity
\begin{equation*}
    \fr \in L^{\infty}(0,T;L^2(0,R)) \cap L^2(0,T;H^1(R/2,R)), \qquad \hr, \gr \in L^2(0,T;L^2(0,R))
\end{equation*}
such that, along a subsequence that we do not relabel,
\begin{alignat}{1}
    \fa \overset{\ast}{\rightharpoonup} \fr &\quad \text{in}\quad L^{\infty}(0,T;L^2(0,R)), \label{eq:weaks_conv_Reps}\\
    \fa \rightharpoonup \fr &\quad \text{in}\quad L^2(0,T;H^1(R/2,R)), \label{eq:weak_conv_Reps}\\
    x\partial_x\fa \rightharpoonup \hr &\quad \text{in} \quad L^2(0,T;L^2(0,R)),\\
    \sqrt{\varepsilon}\partial_x\fa \rightharpoonup \gr &\quad \text{in} \quad L^2(0,T;L^2(0,R)), \label{eq:weak_conv_Reps_eps}
\end{alignat}
as $\varepsilon \to 0^+$. Moreover, by the weak convergence \eqref{eq:weak_conv_Reps} and the linearity and continuity of the trace operator $ \text{Tr} \colon L^2(0,T;H^1(R/2,R)) \to L^2(0,T)$,  we have
\begin{alignat}{1}
    \fa(\cdot,R) \rightharpoonup \fr(\cdot,R) &\quad \text{in}\quad L^2(0,T). \label{eq:tr_weak_conv_Reps}
\end{alignat}
We claim that $\hr = x\partial_x\fr$. Indeed, the weak-$*$ convergence \eqref{eq:weaks_conv_Reps} implies that $\fa \to \fr$ in the sense of distributions on $(0,T)\times(0,R)$, hence $\partial_x \fa \to \partial_x \fr$ and, since $x$ is smooth, $x\partial_x \fa \to x\partial_x \fr$ in the same sense. The claim follows from the uniqueness of the distributional limit.
Before taking the limit in equation \eqref{eq:approx_eq_weak}, we rewrite it to make the $ \fa$ time derivative disappear, since we will lose it in the final limit anyway. 
We consider as a test function $\varphi \in H^1(0,T;H^1(0,R))$ such that $\varphi(T,\cdot) = 0$, integrate in time on the interval $(0,T)$. Integrating by parts in the $\partial_t \fa$ term, we have 
\begin{equation*}
    \int_0^T \langle \partial_t \fa, \varphi \rangle \dt = - \int_0^T \int_0^R \fa \partial_t \varphi \dx \dt  - \int_0^R f_0 \varphi(0,\cdot) \dx,
\end{equation*}
having also exploited the initial condition \eqref{eq:approx_ic}. Thus, we get:
\begin{equation*}
    \begin{split}
        & -\int_0^T\int_0^R \fa  \partial_t\varphi \dx \dt  + \int_0^T\int_0^R
        \Big[ \big(\zeta x - \alpha\big)\fa + \gamma (x^2 + \varepsilon) \partial_x \fa \Big] \partial_x \varphi\dx \dt\\
        &\quad = \int_0^R f_0 \varphi(0,\cdot) \dx - \int_0^T(\zeta R - \alpha)^- \fa(\cdot,R) \varphi(\cdot,R) \dt.
    \end{split}
\end{equation*}
Since this equation is linear, the convergences above are enough to pass to the limit, exploiting the boundedness of $\zeta, \alpha, \gamma$ by hypothesis \ref{hyp:coeff}. Notice that the $\varepsilon$-term goes to $0$ thanks to the weak convergence \eqref{eq:weak_conv_Reps_eps} and the presence of an extra factor $\sqrt{\varepsilon}$. Summarizing, the limit has the regularity
\begin{equation*}
    \fr \in L^{\infty}(0,T;L^2(0,R)) \cap L^2(0,T; H^1(R/2,R)), \qquad x \partial_x\fr \in L^2(0,T; L^2(0,R)),
\end{equation*}
and satisfies
\begin{equation}\label{eq:second_approx}
  \begin{split}
    & -\int_0^T\int_0^R \fr  \partial_t\varphi \dx \dt  + \int_0^T\int_0^R
    \Big[ \big(\zeta x - \alpha\big)\fr + \gamma x^2  \partial_x \fr \Big]
     \partial_x \varphi\dx \dt\\
    &\quad = \int_0^R f_0 \varphi(0,\cdot) \dx - \int_0^T(\zeta R - \alpha)^- \fr(\cdot,R) \varphi(\cdot,R) \dt
  \end{split}
\end{equation}
for every test function $\varphi \in H^1(0,T; H^1(0,R))$ such that $\varphi(T,\cdot) = 0$.

\paragraph{Passing to the limit as $R\to +\infty$.}
By the lower semicontinuity of the norm, $\fr$ satisfies the estimate \eqref{eq:a_priori_est} for $\varepsilon = 0$, and \eqref{eq:a_priori_est_2} as it is.
Thus, by the Banach--Alaoglu Theorem (see, e.g., \cite{brezis2011}), there exists a function $f$ such that, along a subsequence that we do not relabel,
\begin{alignat}{2}
    \chi_{[0,R]}\fr &\overset{\ast}{\rightharpoonup} f &&\quad \text{in}\quad L^{\infty}(0,T;L^2(0,+\infty)), \label{eq:weaks_conv_R}\\
    \chi_{[0,R]}x\partial_x\fr &\rightharpoonup x \partial_x f &&\quad \text{in} \quad L^2(0,T;L^2(0,+\infty)). \label{eq:weak_conv_R}
\end{alignat}
The limit in \eqref{eq:weak_conv_R} can be identified with $x\partial_x f$ proceeding as before, using test functions supported in $(0,T)\times(0,R_0)$ for an arbitrary $R_0>0$ and taking $R > R_0$, so that the jump of $\chi_{[0,R]}\fr$ at $x=R$ plays no role. We consider a fixed but arbitrary function $\varphi \in C^{\infty}_c([0,T) \times [0,+\infty))$, whose restriction to $[0,T) \times [0,R]$ can be used as a test function in \eqref{eq:second_approx}. For any $R$ large enough, the support of $\varphi$ is contained in $[0,T) \times [0, R)$, thus the second term on the right-hand side vanishes. By the linearity of the equation, the boundedness of $\zeta, \alpha, \gamma$, and the compact support of $\varphi$, the convergences \eqref{eq:weaks_conv_R}--\eqref{eq:weak_conv_R} allow us to pass to the limit in \eqref{eq:second_approx}. The initial-time term does not depend on $R$, since $\int_0^R f_0 \varphi(0,\cdot)\dx = \int_0^{+\infty} f_0 \varphi(0,\cdot)\dx$ as soon as the support of $\varphi$ is contained in $[0,T)\times[0,R)$.
Thus, $f$ is a weak solution of \eqref{eq:fp} in the sense of \zcref{definition:weak_sol}. Moreover, by \eqref{eq:a_priori_est} and the lower semicontinuity of the $L^2$-norm, \eqref{eq:energy_ineq} holds.
    
\subsubsection{Uniqueness}
Due to the linearity of the equation \eqref{eq:main_eq_weak}, to prove uniqueness it is enough to show that if $f_0 = 0$ and $f$ is a weak solution according to \zcref{definition:weak_sol}, then $f \equiv 0$. First of all, we introduce the following short notation for the flux
\begin{equation*}
    \mathcal{J}(t,x) \coloneqq (\zeta(t)x - \alpha(t))f + \gamma(t)x^2 \partial_x f,
\end{equation*}
so that $f$ solves
\begin{equation}\label{eq:main_eq_uniq}
    -\int_0^T \int_0^{+\infty} f \partial_t \varphi\dx\dt + \int_0^T \int_0^{+\infty} \mathcal{J} \partial_x \varphi\dx\dt = 0 
\end{equation}
 for all $\varphi \in C^{\infty}_c([0,T) \times [0,+\infty))$. Then, as already anticipated, we introduce the spatial primitive of $f$
 \begin{equation*}
     \mathcal{F}(t,x) \coloneqq \int_0^x f(t,y) \dy
 \end{equation*}
and we notice that, by the H\"older inequality, 
\begin{equation} \label{eq:F_ineq}
    \begin{split}
        |\mathcal{F}(t,x)| &\leq \int_0^{+\infty} \chi_{(0,x)}(y) |f(t,y)| \dy \leq \sqrt{x} \norm{f(t,\cdot)}_{L^2(0,+\infty)}\\
        &\leq \sqrt{x} \norm{f}_{L^{\infty}(0,T; L^2(0,+\infty))}
    \end{split}
\end{equation}
for a.e. $t \in (0,T)$. Thus, $\mathcal{F}$ belongs at least to the space $L^{\infty}(0,T; H^1_{loc}([0,+\infty)))$.

\paragraph{The equation satisfied by $\mathcal{F}$.}
For every $\psi \in C^{\infty}_c([0,T) \times [0,+\infty))$, we can define 
\begin{equation*}
    \varphi(t,x) \coloneqq \int_x^{+\infty} \psi(t,y) \dy
\end{equation*}
which belongs to $C^{\infty}_c([0,T) \times [0,+\infty))$ itself and satisfies
\begin{equation*}
    \partial_x \varphi(t,x) = - \psi(t,x),\qquad \partial_t\varphi(t,x) = \int_x^{+\infty} \partial_t \psi(t,y) \dy
\end{equation*}
for every $(t,x) \in [0,T) \times [0,+\infty)$. Thus, for every $\psi \in C^{\infty}_c([0,T) \times [0,+\infty))$, we can use the corresponding $\varphi$ as a test function in \eqref{eq:main_eq_uniq}. The second term can be easily rewritten as
\begin{equation*}
    \begin{split}
       \int_0^T \int_0^{+\infty} \mathcal{J}(t,x) \partial_x \varphi(t,x) \dx \dt  = - \int_0^T \int_0^{+\infty} \mathcal{J}(t,x) \psi(t,x) \dx \dt,
    \end{split}
\end{equation*}
while the first one needs slightly more work. Using Fubini's theorem to change the order of the integrals, we get:
\begin{equation*}
    \begin{split}
        &- \int_0^T\int_0^{+\infty} f(t,x) \partial_t \varphi(t,x) \dx \dt = - \int_0^T\int_0^{+\infty} f(t,x) \int_x^{+\infty} \partial_t \psi(t,y) \dy \dx \dt\\
        &\quad = - \int_0^T\int_0^{+\infty}\int_0^{+\infty} f(t,x) \partial_t\psi(t,y) \chi_{(x,+\infty)}(y) \dy \dx \dt\\
        &\quad = - \int_0^T\int_0^{+\infty}\int_0^{+\infty} f(t,x) \partial_t \psi(t,y) \chi_{(0,y)}(x) \dx \dy \dt\\
        &\quad = - \int_0^T\int_0^{+\infty}\int_0^y f(t,x) \partial_t \psi(t,y) \dx \dy \dt = - \int_0^T\int_0^{+\infty} \mathcal{F}(t,y) \partial_t \psi(t,y) \dy \dt.
    \end{split}
\end{equation*}
Therefore, we have proven that
\begin{equation}\label{eq:F_deriv_distribution}
    - \int_0^T\int_0^{+\infty} \mathcal{F}(t,x) \partial_t \psi(t,x) \dx \dt = \int_0^T \int_0^{+\infty} \mathcal{J}(t,x) \psi(t,x) \dx \dt
\end{equation}
for all $\psi \in C^{\infty}_c([0,T) \times [0,+\infty))$.

\paragraph{Weighted time regularity for $\mathcal{F}$.} 
We define the $\omega$-weighted $L^2$-space 
\begin{equation*}
    X \coloneqq L^2((0,+\infty), \omega \dx), \qquad   (u,v)_X \coloneqq \int_0^{+\infty} u \, v \, \omega \dx,
\end{equation*}
where $\omega(x) \coloneqq (1 + x)^{-4}$. The weight has been chosen so that both $x \omega(x)$ and $x^2 \omega(x)$ are bounded and integrable at $+\infty$, and its derivatives decay faster than $\omega$ itself ($(1 + x)^{-k}$ for every $k > 3$ would suffice). Moreover, since $\omega$ is continuous and positive on $[0,+\infty)$, $X$ is a separable Hilbert space (see, e.g., \cite[Ch.~4]{brezis2011}).
Building on \eqref{eq:F_deriv_distribution} we aim to prove that $\mathcal{F} \in H^1(0,T;X)$ and that $\partial_t \mathcal{F} = \mathcal{J}$. To this end, we notice that, by inequality \eqref{eq:F_ineq}, 
\begin{equation*}
   \begin{split}
        \norm{\mathcal{F}(t,\cdot)}_X^2 &= \int_0^{+\infty} |\mathcal{F}(t,x)|^2 \omega(x) \dx \leq \norm{f}_{L^{\infty}(0,T;L^2(0,+\infty))}^2 \int_0^{+\infty} \frac{x}{(1 + x)^4} \dx\\
        &\leq C \norm{f}_{L^{\infty}(0,T;L^2(0,+\infty))}^2 ,
   \end{split}
\end{equation*}
therefore $\mathcal{F} \in L^{\infty}(0,T;X)$.
Moreover, exploiting the fact that $\zeta, \alpha, \gamma \in L^{\infty}(0,T)$ and the regularity of $f$, we obtain
\begin{equation*}
    \begin{split}
        \norm{\mathcal{J}}_{L^2(0,T;X)}^2 &= \int_0^T\int_0^{+\infty} |\mathcal{J}|^2 \omega \dx \dt \leq C \int_0^T\int_0^{\infty} \big[( x + 1)^2 |f|^2 + x^4 |\partial_x f|^2 \big] \omega \dx \dt\\
        & \leq C \big( \norm{f}_{L^2(0,T;L^2(0,+\infty))}^2 + \norm{x \partial_x f}_{L^2(0,T;L^2(0,+\infty))}^2 \big),
    \end{split}
\end{equation*}
where we have also used that $(x +1)^2 \omega$ and $x^2\omega$ are bounded thanks to the decay of $\omega$ at $+\infty$. Thus, $\mathcal{J} \in L^2(0,T;X)$. It remains to be proven that $\partial_t \mathcal{F} = \mathcal{J}$, i.e., that 
\begin{equation*}
    -\int_0^T \theta'(t) \big(\mathcal{F}(t,\cdot), \chi\big)_X \dt = \int_0^T \theta(t) \big( \mathcal{J}(t,\cdot), \chi\big)_X \dt
\end{equation*}
for all $\chi \in X$, $\theta \in C^{\infty}_c(0,T)$. But this is an easy consequence of \eqref{eq:F_deriv_distribution}: choosing as a test function $\psi(t,x) = \theta(t) \chi(x) \omega(x)$ for $\theta \in  C^{\infty}_c(0,T)$ and $\chi \in  C^{\infty}_c(0,+\infty)$, one obtains exactly the previous formula for a more regular $\chi$, and then it is enough to exploit the density of $C^{\infty}_c(0,+\infty)$ in $X$ to close the argument. 

\paragraph{$\mathcal{F}$ initial datum.}
Since $\mathcal{F} \in H^1(0,T;X) \hookrightarrow C^0([0,T];X)$, $\mathcal{F}(0,\cdot)$ makes sense and belongs to $X$.
We look back at the equation \eqref{eq:F_deriv_distribution} and we choose again $\psi(t,x) = \theta(t) \chi(x) \omega(x)$ as a test function, this time for $\theta \in  C^{\infty}_c([0,T))$ with $\theta(0) = 1$ and $\chi \in  C^{\infty}_c(0,+\infty)$. Integrating by parts on the left-hand side, we get
\begin{equation*}
    \begin{split}
         &\int_0^T \theta(t) \big(\mathcal{J}(t,\cdot), \chi\big)_X \dt + \big(\mathcal{F}(0,\cdot), \chi\big)_X\\
         &= -\int_0^T \theta'(t) \big(\mathcal{F}(t,\cdot), \chi\big)_X \dt = \int_0^T \theta(t) \big( \mathcal{J}(t,\cdot), \chi\big)_X \dt,
    \end{split}
\end{equation*}
exploiting the fact that $\partial_t \mathcal{F} = \mathcal{J}$ and that $\theta(T) = 0$. Thus, a comparison between the right- and left-hand sides leads to
\begin{equation*}
    \big(\mathcal{F}(0,\cdot), \chi\big)_X = 0  \qquad \forall \chi \in C^{\infty}_c(0,+\infty).
\end{equation*}
Since $C^{\infty}_c(0,+\infty)$ is dense in $X$, we conclude that $\mathcal{F}(0,\cdot) = 0$ in $X$.
Thus, in particular, we have
\begin{equation}\label{eq:Gronwall_0}
     \begin{split}
         \norm{\mathcal{F}(t,\cdot)}_X^2 &= \norm{\mathcal{F}(t,\cdot)}_X^2 - \norm{\mathcal{F}(0,\cdot)}_X^2 = \int_0^t \frac{\mathrm{d}}{\mathrm{d}s} \norm{\mathcal{F}(s,\cdot)}_X^2 \ds\\
         &= 2 \int_0^t \big(\partial_t \mathcal{F}(s,\cdot), \mathcal{F}(s,\cdot)\big)_X \ds= 2\int_0^t\int_0^{+\infty} \mathcal{J}(s,x) \mathcal{F}(s,x) \omega(x) \dx \ds,
     \end{split}
\end{equation}
for a.e. $t \in (0,T)$.

\paragraph{Integration by parts.}  Our next goal is to rewrite the right-hand side of \eqref{eq:Gronwall_0} in a form that exhibits the term $\mathcal{F}^2$ 
and is suitable for an application of Gronwall's inequality. Substituting the explicit expression of the flux $\mathcal{J}$ and integrating by parts in space, we obtain
\begin{equation}\label{eq:int_by_parts}
    \begin{split}  
        &\int_0^t\int_0^{+\infty} \mathcal{J}(s,x) \mathcal{F}(s,x) \omega(x) \dx \ds\\
        &\quad = \int_0^t\int_0^{+\infty} \Big[ (\zeta(s)x - \alpha(s)) \partial_x \mathcal{F}(s,x) + \gamma(s)x^2 \partial_x f(s,x)  \Big]  \mathcal{F}(s,x) \omega(x) \dx \ds\\
        &\quad = -\int_0^t\int_0^{+\infty} \partial_x \Big[ (\zeta(s)x - \alpha(s))\mathcal{F}(s,x) \omega(x) \Big] \mathcal{F}(s,x) \dx \ds\\
        &\quad\quad +\int_0^t\int_0^{+\infty} \gamma(s)x^2 \partial_x f(s,x)  \mathcal{F}(s,x) \omega(x) \dx \ds,
    \end{split}
\end{equation}
where we still need to prove that the boundary terms vanish. To this end, we introduce the function
\begin{equation*}
    \begin{split}
        g_1(s,x) &\coloneqq (\zeta(s)x - \alpha(s))\mathcal{F}(s,x)^2 \omega(x),
    \end{split}
\end{equation*}
and we observe that, for a.e. $s \in (0,t)$,
\begin{itemize}
    \item $g_1(s,0) = 0$, because $\mathcal{F}(s,0) = 0$,
    \item $|g_1(s,x)| \leq C (x + 1) x \norm{f}_{L^{\infty}(0,T;L^2(0,+\infty))}^2 \omega(x) \leq C ( x + 1 )^{-2}$, thus $g_1(s,x) \to 0$ as $x \to +\infty$.
\end{itemize}
Moreover, the integrals in \eqref{eq:int_by_parts} are finite and $\partial_x g_1(s,\cdot) \in L^1(0,+\infty)$. Indeed, $\partial_x g_1 = \partial_x\big((\zeta x - \alpha)\omega\big) \mathcal{F}^2 + 2(\zeta x - \alpha)\omega f \mathcal{F}$ and, by \eqref{eq:F_ineq} and the boundedness of $\zeta, \alpha$,
\begin{equation*}
    \begin{split}
    &\big|\partial_x\big((\zeta(s) x - \alpha(s))\omega(x)\big)\big| \mathcal{F}(s,x)^2 \leq \frac{C x}{(1+x)^{4}},\\
    &\big|(\zeta(s) x - \alpha(s))\omega(x) f(s,x) \mathcal{F}(s,x)\big| \leq \frac{C\,|f(s,x)|}{(1+x)^{5/2}},
    \end{split}
\end{equation*}
where both right-hand sides belong to $L^1(0,+\infty)$, with norms bounded uniformly for a.e. $s$.
Therefore, for a.e. $s \in (0,t)$, it holds
\begin{equation} \label{eq:int_deriv_1}
    \int_0^{+\infty} \partial_x g_1(s,x) \dx = - g_1(s,0) = 0.
\end{equation}
Going back to the equality \eqref{eq:int_by_parts}, we now compute the space-derivative, obtaining
\begin{equation}\label{eq:int_by_parts_2}
    \begin{split}
        &\int_0^t\int_0^{+\infty} \mathcal{J}(s,x) \mathcal{F}(s,x) \omega(x) \dx \ds\\
        &\quad = - \int_0^t\int_0^{+\infty} \Big[\partial_x\Big((\zeta(s)x - \alpha(s))\omega(x) \Big)\mathcal{F}(s,x)^2\Big] \dx \ds\\
        &\quad \quad - \int_0^t\int_0^{+\infty} \Big[(\zeta(s)x - \alpha(s)) f(s,x) \mathcal{F}(s,x) \omega(x) \Big] \dx \ds\\
        &\quad \quad + \int_0^t\int_0^{+\infty} \gamma(s)x^2 \partial_x f(s,x)  \mathcal{F}(s,x) \omega(x) \dx \ds\\
        &\quad = - \int_0^t\int_0^{+\infty} \Big[\partial_x\Big((\zeta(s)x - \alpha(s))\omega(x) \Big)\mathcal{F}(s,x)^2 + \mathcal{J}(s,x) \mathcal{F}(s,x) \omega(x) \Big] \dx \ds\\
        &\quad \quad + 2 \int_0^t\int_0^{+\infty} \gamma(s)x^2 \partial_x f(s,x)  \mathcal{F}(s,x) \omega(x) \dx \ds,
    \end{split}
\end{equation}
where, to get the last identity, we added and subtracted the term needed to make the flux $\mathcal{J}$ appear. To conclude, we only need to deal with the last term on the right-hand side. Again, we proceed by integrating by parts in $x$, leading to 
\begin{equation}\label{eq:int_by_parts_3}
    \begin{split}
        &\int_0^t\int_0^{+\infty} \gamma(s)x^2 \partial_x f(s,x)  \mathcal{F}(s,x) \omega(x) \dx \ds\\
        &\quad = -  \int_0^t\int_0^{+\infty} \gamma(s) \partial_x \Big[ x^2 \mathcal{F}(s,x) \omega(x) \Big] f(s,x) \dx \ds,
    \end{split}
\end{equation}
where, as before, we need to justify the vanishing boundary term. We define
\begin{equation*}
    g_2(s,x) \coloneqq  \gamma(s) x^2 \mathcal{F}(s,x) \omega(x) f(s,x).
\end{equation*}
In the following, we are going to prove that $g_2(s,\cdot) \in W^{1,1}(0,+\infty)$  for a.e. $s \in (0,t)$, so that 
\begin{equation*}
     g_2(s,x) \to 0 \qquad \text{as} \qquad x \to +\infty.
\end{equation*}
Making use of the boundedness of $\zeta, \alpha, \gamma$ and of the inequality \eqref{eq:F_ineq} for $\mathcal{F}$, we get
\begin{equation*}
    \begin{split}
        |g_2(s,x)| &\leq C \frac{x^{5/2}}{(1 + x)^4}  \norm{f}_{L^{\infty}(0,T; L^2(0,+\infty))} |f(s,x)| \leq C \frac{1}{(1 + x)^{3/2}} |f(s,x)|\\
        & \leq C \left(\frac{1}{(1 + x)^{3}} + |f(s,x)|^2\right),
    \end{split}
\end{equation*}
having also employed the Young inequality.
Thus, $g_2(s,\cdot)$ belongs to $L^1(0,+\infty)$ for a.e. $s \in (0,t)$.
We now compute and bound its derivative:
\begin{align*}
    &|\partial_x g_2(s,x)|\\
    &\quad = \gamma(s)\Big|2 x \mathcal{F}(s,x) \omega(x) f(s,x) +  x^2  \omega(x) f(s,x)^2\\
    &\quad \quad - 4 x^2 \mathcal{F}(s,x) \frac{1}{(x + 1)^5} f(s,x) + x^2 \mathcal{F}(s,x) \omega(x) \partial_x f(s,x) \Big|\\
    &\quad \leq C \bigg[ x^{3/2}  \norm{f}_{L^{\infty}(0,T; L^2(0,+\infty))} \omega(x) |f(s,x)|+ x^2 \omega(x) |f(s,x)|^2\\
    &\quad \quad + \frac{x^{5/2}}{(x + 1)^5}  \norm{f}_{L^{\infty}(0,T; L^2(0,+\infty))} |f(s,x)|\\
    &\quad \quad + x^{3/2}  \norm{f}_{L^{\infty}(0,T; L^2(0,+\infty))} \omega(x) |x \partial_x f(s,x)|\bigg]\\
    &\quad \leq  C \bigg[\frac{1}{(x+1)^2} |f(s,x)| + \frac{1}{(x+1)^2} |f(s,x)|^2 + \frac{1}{(x+1)^{5/2}} \big(|f(s,x)| + |x \partial_x f(s,x)|\big)\bigg],
\end{align*}
where the right-hand side belongs to $L^1(0,+\infty)$ for a.e. $s$. 
Since $g_2(s,\cdot) \in W^{1,1}(0,+\infty)$, it has a continuous representative on $[0,+\infty)$. Moreover, $g_2(s,0) = 0$: indeed, by the first estimate above, $|g_2(s,x)|/x \leq C x^{3/2} |f(s,x)|$, which belongs to $L^1(0,1)$, and this would be impossible if $g_2(s,0) \neq 0$, since $1/x \notin L^1(0,1)$. Finally, since each of the four terms in $\partial_x g_2$ has been bounded separately, the integrals in \eqref{eq:int_by_parts_3} are finite. Thus, the formula \eqref{eq:int_deriv_1} holds also for $g_2$.
Now that \eqref{eq:int_by_parts_3} has been proved, we compute the derivative on the right-hand side, exploit the fact that $\partial_x \mathcal{F} = f$, and again integrate by parts, leading to:
\begin{equation}\label{eq:int_by_parts_4}
    \begin{split}
        &\int_0^t\int_0^{+\infty} \gamma(s)x^2 \partial_x f(s,x)  \mathcal{F}(s,x) \omega(x) \dx \ds\\
        &\quad =  -  \int_0^t\int_0^{+\infty} \gamma(s) \Big[ \partial_x \Big( x^2 \omega(x) \Big) \mathcal{F}(s,x) f(s,x) + x^2 \omega(x) f(s,x)^2 \Big]\dx \ds\\
        &\quad =  -  \int_0^t\int_0^{+\infty} \gamma(s) \Big[  \frac{1}{2} \partial_x \Big( x^2 \omega(x) \Big) \partial_x \mathcal{F}(s,x)^2 + x^2 \omega(x) f(s,x)^2 \Big]\dx \ds\\
        &\quad = \frac{1}{2} \int_0^t\int_0^{+\infty} \gamma(s) \partial^2_{xx} \Big( x^2 \omega(x) \Big) \mathcal{F}(s,x)^2 \dx \ds\\
        &\quad \quad - \int_0^t\int_0^{+\infty} \gamma(s) x^2 \omega(x) f(s,x)^2 \dx \ds.
    \end{split}
\end{equation}
It is easy to see that the boundary terms from the integration by parts vanish, introducing the function
\begin{equation*}
    g_3(s,x) \coloneqq \frac{1}{2}\gamma(s) \partial_x \Big( x^2 \omega(x) \Big) \mathcal{F}(s,x)^2,
\end{equation*}
and noticing that, for a.e. $s \in (0,t)$,
\begin{itemize}
   \item $g_3(s,0) = 0$ because $\mathcal{F}(s,0) = 0$,
   \item $|g_3(s,x)| = | \gamma(s)/2 \big(2x \omega(x) - 4 x^2(x + 1)^{-5} \big) \mathcal{F}(s,x)^2| \leq C (x + 1)^{-2}$, therefore $g_3(s,x) \to 0$ as $x \to +\infty$.
\end{itemize}
Moreover, since $|\partial_x(x^2\omega(x))| \leq C(1+x)^{-3}$ and $|\partial^2_{xx}(x^2\omega(x))| \leq C(1+x)^{-4}$, by \eqref{eq:F_ineq} all the integrands in \eqref{eq:int_by_parts_4} belong to $L^1(0,+\infty)$ for a.e. $s$, with norms bounded uniformly in $s$; in particular, so does $\partial_x g_3(s,\cdot)$. Thus, formula \eqref{eq:int_deriv_1} holds for $g_3$, and the proof of \eqref{eq:int_by_parts_4} is finished. Now we plug \eqref{eq:int_by_parts_4} into equation \eqref{eq:int_by_parts_2} and we rearrange some terms, obtaining:
\begin{equation}\label{eq:int_by_parts_5}
   \begin{split}
        & 2 \int_0^t\int_0^{+\infty} \mathcal{J}(s,x) \mathcal{F}(s,x) \omega(x) \dx \ds \\
        &\quad = - \int_0^t\int_0^{+\infty} \Big[\partial_x\Big((\zeta(s)x - \alpha(s))\omega(x) \Big) - \gamma(s) \partial^2_{xx} \Big( x^2 \omega(x) \Big) \Big] \mathcal{F}(s,x)^2 \dx \ds\\
        &\quad \quad -  2 \int_0^t\int_0^{+\infty} \gamma(s) x^2 \omega(x) f(s,x)^2 \dx \ds.
   \end{split}
\end{equation}

\paragraph{Conclusion through Gronwall inequality.} Our goal is now to bound from above the right-hand side in equation \eqref{eq:Gronwall_0}, rewritten thanks to \eqref{eq:int_by_parts_5}, i.e.,
  \begin{equation*}
   \begin{split}
        \norm{\mathcal{F}(t,\cdot)}_X^2 &= - \int_0^t\int_0^{+\infty} \Big[\partial_x\Big((\zeta(s)x - \alpha(s))\omega(x) \Big) - \gamma(s) \partial^2_{xx} \Big( x^2 \omega(x) \Big) \Big] \mathcal{F}(s,x)^2 \dx \ds\\
        &\quad -  2 \int_0^t\int_0^{+\infty} \gamma(s) x^2 \omega(x) f(s,x)^2 \dx \ds.
   \end{split}
\end{equation*}
Thus, we point out that the second term on the right-hand side is nonpositive thanks to the hypothesis $\gamma \geq 0$, and we now focus on the first one. We compute the derivatives of the terms in parentheses
\begin{equation*}
   \begin{split}
       &\partial_x\Big((\zeta(s)x - \alpha(s))\omega(x) \Big) - \gamma(s) \partial^2_{xx} \Big( x^2 \omega(x) \Big)\\
       &\quad =  \zeta(s) \omega(x) + (\zeta(s)x - \alpha(s)) \omega'(x) - \gamma(s) \big( 2\omega(x) + 4 x \omega'(x) + x^2 \omega''(x)\big)\\
       &\quad = \big( \zeta(s) - 2 \gamma(s)\big) \omega(x) + \big(\zeta(s)x - \alpha(s) -4\gamma(s)x\big) \omega'(x) -\gamma(s)x^2 \omega''(x),
   \end{split}
\end{equation*}
and then we observe that:
\begin{equation*}
   \begin{split}
       |\omega'(x)| &= \bigg|-\frac{4}{(x + 1)^5}\bigg| = \bigg|-\frac{4}{(x + 1)} \omega(x)\bigg| \leq 4 \frac{ \omega(x)}{(x + 1)},\\
        |\omega''(x)| &= \bigg|\frac{20}{(x + 1)^6}\bigg| = \bigg|\frac{20}{(x + 1)^2} \omega(x)\bigg| \leq 20 \frac{\omega(x)}{(x + 1)^2}. 
   \end{split}
\end{equation*}
Thus, exploiting the boundedness of $\zeta, \alpha, \gamma$, we get
\begin{equation*}
   \begin{split}
       &\Big|\partial_x\Big((\zeta(s)x - \alpha(s))\omega(x) \Big) - \gamma(s) \partial^2_{xx} \Big( x^2 \omega(x) \Big)\Big|\\
       &\quad \leq C \Big( \omega(x) + (x + 1) |\omega'(x)| + x^2 |\omega''(x)| \Big) \leq C \omega(x).
   \end{split}
\end{equation*}
In conclusion, we get 
\begin{equation*}
   \begin{split}
       \norm{\mathcal{F}(t,\cdot)}_X^2 \leq C \int_0^t \int_0^{+\infty} \mathcal{F}(s,x)^2 \omega(x) \dx \ds =  C \int_0^t \norm{\mathcal{F}(s,\cdot)}_X^2 \ds
   \end{split}
\end{equation*}
for a.e. $t \in (0,T)$. Applying the Gronwall inequality, it follows that $\norm{\mathcal{F}(t,\cdot)}_X^2 = 0$ for a.e. $t$, therefore $\mathcal{F}(t,x) = 0$ for a.e. $(t,x) \in (0,T) \times (0,+\infty)$. In particular, for a.e. $t \in (0,T)$ and for a.e. $x_1, x_2 \in (0,+\infty)$ such that $x_1 \leq x_2$, we have
\begin{equation*}
    \int_{x_1}^{x_2} f(t,y) \dy = \mathcal{F}(t,x_2) - \mathcal{F}(t,x_1) = 0.
\end{equation*}
It follows that $f(t,x) = 0$ for a.e. $(t,x) \in (0,T) \times (0,+\infty)$.

\subsection{Proof of \zcref{lemma:add_prop}}
By \zcref{thm:wellposedness}, the weak solution $f$ coincides with the limit of the approximate solutions constructed in \zcref{subsec:linear_existence}. Hence, every property proved for $\fa$ or $\fr$ and preserved by the limits $\varepsilon \to 0^+$ and $R \to +\infty$ holds for $f$.

\paragraph{Nonnegativity.}
This property will be proved at the approximate level and then shown to be preserved by the limit. Going back to the system~\eqref{eq:approx} and the variational equality~\eqref{eq:approx_eq_weak} in the definition of weak solution, we take as a test function $\varphi = - (\fa)^-$, obtaining:
\begin{equation*}
    \begin{split}
        &\frac{1}{2} \difft \int_0^R |(\fa)^-|^2 \dx + \gamma(t) \int_0^R (x^2 + \varepsilon) |\partial_x (\fa)^-|^2 \dx\\
        & \quad = -\int_0^R (\zeta(t)x - \alpha(t)) (\fa)^- \partial_x \big[(\fa)^-\big] \dx -(\zeta(t)R - \alpha(t))^- |\fa(t,R)^-|^2.
    \end{split}
\end{equation*}
The boundary term on the right-hand side is nonpositive, thus, it can be dropped. Then, we exploit the fact that $\gamma$ is bounded away from zero and that $\alpha, \zeta \in L^{\infty}(0,T)$ by hypothesis \ref{hyp:coeff}. Applying the Young inequality to the first term on the right-hand side, we have
\begin{equation*}
    \begin{split}
        &\frac{1}{2} \difft \int_0^R |(\fa)^-|^2 \dx + \underline{\gamma}\varepsilon \int_0^R |\partial_x (\fa)^-|^2 \dx\\
        &\quad \leq \big(\norm{\zeta}_{L^{\infty}(0,T)}R + \norm{\alpha}_{L^{\infty}(0,T)}\big)  \int_0^R |(\fa)^-| \, \big|\partial_x \big[(\fa)^-\big]\big| \dx\\ 
        &\quad \leq C(R,\varepsilon) \int_0^R |(\fa)^-|^2 \dx + \frac{\underline{\gamma} \varepsilon}{2} \int_0^R \big|\partial_x \big[(\fa)^-\big]\big|^2 \dx.
    \end{split}
\end{equation*}
After rearranging the terms, removing the one related to the $x$-derivative, and integrating in time over $(0,t)$, we end up with
\begin{equation*}
    \int_0^R |(\fa)^-|^2 \dx \leq C(R,\varepsilon) \int_0^t\int_0^R |(\fa)^-|^2 \dx\ds,
\end{equation*}
because the initial value is nonnegative.
Thanks to the Gronwall inequality, we have that 
\begin{equation*}
    \int_0^R |(\fa)^-|^2 \dx = 0
\end{equation*}
for a.e. $t \in (0,T)$. Thus, $\fa \geq 0$ a.e. in $(0,T) \times (0,R)$. Since nonnegativity is a property preserved, e.g., by the $L^2$-weak convergence, $\fr$ is nonnegative. Therefore, for the same reason, $f$ is nonnegative.

\paragraph{Boundedness.} Again we prove \eqref{eq:bound_est} at the approximate level, since this estimate is preserved by $L^2$-weak convergence. Assume for the moment that $f_0 \geq 0$, so that $\fa \geq 0$. Since $f_0 \in L^{\infty}(0,+\infty) \cap L^2(0,+\infty)$, then, for every $p \geq 2$, it holds
\begin{equation*}
    \|f_0\|_{L^p}^p = \int_0^{+\infty} |f_0|^p \dx \leq \|f_0\|_{L^{\infty}(0,+\infty)}^{p-2}\int_0^{+\infty} |f_0|^2 \dx.
\end{equation*}
Thus, we have
\begin{equation}\label{eq:Lp_interp_ineq}
    \|f_0\|_{L^p(0,+\infty)} \leq \|f_0\|_{L^{\infty}(0,+\infty)}^{\frac{p-2}{p}} \|f_0\|_{L^2(0,+\infty)}^{\frac{2}{p}}.
\end{equation}
We will prove boundedness of $\fa$ by means of $L^p$ estimates, uniform in $p$, and then letting $p \to +\infty$. We take $\varphi = p (\fa)^{p-1}$ as test function in \eqref{eq:approx_eq_weak}, implicitly using the nonnegativity of $\fa$ so that its $(p-1)$ power makes sense. Notice that a complete rigorous approach would require truncating this function to be sure that it belongs to $H^1(0,R)$ and then, provided the following estimates are independent of the truncation, passing to the limit in the truncation parameter. We do not do it since it is classical and we want to avoid overloading the notation. Thus, we obtain
\begin{equation}\label{eq:p_ineq}
    \begin{split}
        \difft \int_0^R (\fa)^p \dx  &= -p(p-1) \int_0^R (\zeta(t)x-\alpha(t))(\fa)^{p-1} \partial_x \fa \dx \\
        &\quad  -p(p-1) \int_0^R  \gamma(t)(x^2+\varepsilon)(\fa)^{p-2}|\partial_x \fa|^2\dx \\
        &\quad -p(\zeta(t)R - \alpha(t))^- (\fa(t,R))^p.
    \end{split}
\end{equation}
Next, we want to bound the right-hand side. Regarding the first term, we have
\begin{equation*}
    \begin{split}
        &-p(p-1) \int_0^R (\zeta(t)x-\alpha(t))(\fa)^{p-1} \partial_x \fa \dx = -(p-1) \int_0^R (\zeta(t)x-\alpha(t))\partial_x\big[(\fa)^p\big] \dx\\
        &\quad=-(p-1) \Big[(\zeta(t)x-\alpha(t))(\fa)^p\Big]^R_0 + (p-1) \zeta(t) \int_0^R (\fa)^p \dx\\
        &\quad=-(p-1) \Big[(\zeta(t)R-\alpha(t))(\fa(t,R))^p + \alpha(t)(\fa(t,0))^p\Big] + (p-1) \zeta(t) \int_0^R (\fa)^p \dx\\
        &\quad \leq -(p-1) \Big[(\zeta(t)R-\alpha(t))(\fa(t,R))^p\Big] + (p-1) \zeta^+(t) \int_0^R (\fa)^p \dx
    \end{split}
\end{equation*}
where we have first integrated by parts, and then have exploited the nonnegativity of $\alpha$ to drop the corresponding boundary term. Going back to \eqref{eq:p_ineq}, we drop the $\gamma$-term since it is nonpositive and we sum the boundary term as follows
\begin{equation*}
    \begin{split}
        &-(p-1) \Big[(\zeta(t)R-\alpha(t))(\fa(t,R))^p\Big] -p(\zeta(t)R - \alpha(t))^- (\fa(t,R))^p\\
        &\quad = -(p-1) (\zeta(t)R-\alpha(t))^+(\fa(t,R))^p\\
        &\quad \quad + \big[(p-1) - p\big](\zeta(t)R-\alpha(t))^-(\fa(t,R))^p \leq 0.
    \end{split}
\end{equation*}
We get:
\begin{equation*}
    \difft \int_0^R (\fa)^p \dx \leq (p-1) \zeta^+(t) \int_0^R (\fa)^p \dx.
\end{equation*}
Integrating in time over $(0,t)$ and then exploiting the Gronwall Lemma, we obtain
\begin{equation*}
    \int_0^R (\fa)^p \dx \leq \bigg(\int_0^{+\infty} (f_0)^p \dx\bigg) e^{(p-1)\int_0^t \zeta^+(s)\ds}.
\end{equation*}
Integrating in time over $(0,t)$, for $t \in (0,T]$, and recalling that $s \mapsto \int_0^s \zeta^+(\tau)\,\mathrm{d}\tau$ is nondecreasing, we obtain
\begin{equation*}
    \int_0^t \int_0^R (\fa)^p \dx \ds \leq t \bigg(\int_0^{+\infty} (f_0)^p \dx\bigg) e^{(p-1)\int_0^t \zeta^+(s)\ds}.
\end{equation*}
Extracting the $p$-th root from both sides and recalling the interpolation estimate \eqref{eq:Lp_interp_ineq}, we have
\begin{equation*}
    \|\fa\|_{L^p((0,t)\times(0,R))} \leq \|f_0\|_{L^{\infty}(0,+\infty)}^{\frac{p-2}{p}} \|f_0\|_{L^2(0,+\infty)}^{\frac{2}{p}} \, T^{\frac{1}{p}} \, e^{\frac{p-1}{p}\int_0^t \zeta^+(s)\ds}.
\end{equation*}
Passing to the limit as $p \to +\infty$ leads to
\begin{equation*}
    \|\fa\|_{L^{\infty}((0,t)\times(0,R))} \leq \|f_0\|_{L^{\infty}(0,+\infty)} e^{\int_0^t \zeta^+(s)\ds},
\end{equation*}
which, by the arbitrariness of $t$, gives \eqref{eq:bound_est} for $\fa$. The same estimate holds for the final limit $f$, since the set of functions $g$ such that $|g(t,x)| \leq \|f_0\|_{L^{\infty}(0,+\infty)} e^{\int_0^t \zeta^+(s)\ds}$ for a.e. $(t,x)$ is convex and closed in $L^2$, hence weakly closed.\\
Finally, drop the assumption $f_0 \geq 0$ and consider problem \eqref{eq:fp} directly. In this case, $f_0 = f_0^+ - f_0^-$ and, since problem \eqref{eq:fp} is linear and the weak solution $f$ is unique, it turns out that $f = f_1 - f_2$, where $f_1$ and $f_2$ are the weak solutions of \eqref{eq:fp} with initial data $f_0^+$ and $f_0^-$, respectively. Since $f_1, f_2 \geq 0$ and both satisfy \eqref{eq:bound_est}, with $\|f_0^\pm\|_{L^\infty(0,+\infty)} \leq \|f_0\|_{L^\infty(0,+\infty)}$, we have $-f_2 \leq f \leq f_1$, and \eqref{eq:bound_est} follows for $f$.

\paragraph{Mass conservation and moments.} 
These two proofs will be performed together because the strategy is the same; the only difference is that the mass case is slightly easier since some terms vanish. 
We notice that $f_0 \in L^2(0,+\infty)$ and $x^k f_0 \in L^1(0,+\infty)$ for an integer $k \geq 1$ imply that $x^j f_0 \in L^1(0,+\infty)$ for every $j=0,\dots,k-1$ because it holds
\begin{equation*}
    \int_0^{+\infty} x^j |f_0(x)| \dx \leq \int_0^1 |f_0(x)| \dx + \int_1^{+\infty} x^k |f_0(x)| \dx \leq \|f_0\|_{L^2(0,1)} + \int_1^{+\infty} x^k |f_0(x)| \dx.
\end{equation*}
In particular, since $x^k f_0 \in L^1(0,+\infty)$ by hypothesis, then $(1 +x^k) f_0 \in L^1(0,+\infty)$.  As before, at the beginning we will work under the additional hypothesis of $f_0 \geq 0$ (cf. Step 1 and Step 2 below), since the general case follows easily (cf. Step 3).\\

\noindent \textit{Step 1: A priori estimate for $\fr$.} We go back to the $R$-level approximate system \eqref{eq:second_approx}. We introduce the notation
\begin{equation*}
    m^{(j)}_R(t) := \int_0^R x^j \fr(t,x) \dx, \qquad W_R(t) := \int_0^R (1 + x^k) \fr(t,x) \dx = m^{(0)}_R(t) + m^{(k)}_R(t)
\end{equation*}
for a.e. $t \in (0,T)$.
Since $\fr \in L^\infty(0,T; L^2(0,R))$ and $(0,R)$ is bounded, all these functions belong to $L^\infty(0,T)$; since $\fr \geq 0$, they are nonnegative. We also set
\begin{equation}\label{eq:W0R_bound}
    W_{0,R} := \int_0^R (1 + x^k) f_0(x) \dx \leq \int_0^{+\infty} (1 + x^k) f_0(x) \dx .
\end{equation}
 We take $\Phi \in C^{\infty}_c([0,T))$ and use $\varphi(t,x)= \Phi(t) (1 + x^k)$ as a test function in \eqref{eq:second_approx}, obtaining:
\begin{equation}\label{eq:W_tested}
    \begin{split}
        &- \int_0^T \Phi'(t) \int_0^R (1 + x^k) \fr(t,x) \dx \dt \\
        &\qquad + k \int_0^T \Phi(t) \int_0^R \Big[ (\zeta(t) x - \alpha(t)) \fr(t,x) + \gamma(t) x^2 \partial_x \fr(t,x) \Big] x^{k-1} \dx \dt \\
        &\qquad = \Phi(0) \int_0^R (1 + x^k) f_0(x) \dx
        - (1 + R^k) \int_0^T \Phi(t) \, \big( \zeta(t) R - \alpha(t) \big)^- \, \fr(t,R) \dt .
    \end{split}
\end{equation}
By definition, the first term on the left-hand side of \eqref{eq:W_tested} is $- \int_0^T \Phi'(t) \, W_R(t) \dt$, and the first term on the right-hand side is $\Phi(0) \, W_{0,R}$. Now we aim to rewrite the second term on the left-hand side of \eqref{eq:W_tested} just in the case of $k \geq 1$ (since if $k = 0$, it simply vanishes).
For almost every $t \in (0,T)$, we split the inner integral in the second term on the left-hand side into three parts:
\begin{equation*}
    \begin{aligned}
        &\int_0^R \Big[ (\zeta(t) x - \alpha(t)) \fr + \gamma(t) x^2 \partial_x \fr \Big] x^{k-1} \dx \\
        &\qquad = \zeta(t) \int_0^R x^k \fr \dx
        - \alpha(t) \int_0^R x^{k-1} \fr \dx
        + \gamma(t) \int_0^R x^{k+1} \partial_x \fr \dx .
    \end{aligned}
\end{equation*}
The first two integrals are $m^{(k)}_R(t)$ and $m^{(k-1)}_R(t)$. We integrate by parts in the third one, obtaining:
\begin{equation*}
\begin{split}
    \int_0^R x^{k+1} \partial_x \fr(t,x) \dx &= R^{k+1} \fr(t,R) - (k+1) \int_0^R x^k \fr(t,x) \dx\\
    & = R^{k+1} \fr(t,R) - (k+1) \, m^{(k)}_R(t),
\end{split}
\end{equation*}
where the boundary term in $0$ vanishes, since $x\fr(t,\cdot) \in H^1(0,R) \hookrightarrow C^0([0,R])$ (recall that $\fr, x\partial_x\fr \in L^2(0,R)$ for a.e. $t$).
Therefore, we deduce that
\begin{equation*}
    \begin{split}
        &\int_0^R \Big[ (\zeta(t) x - \alpha(t)) \fr + \gamma(t) x^2 \partial_x \fr \Big] x^{k-1} \dx \\
        &\qquad = \big( \zeta(t) - (k+1) \gamma(t) \big) m^{(k)}_R(t) - \alpha(t) \, m^{(k-1)}_R(t) + \gamma(t) R^{k+1} \fr(t,R) .
    \end{split}
\end{equation*}
Substituting into \eqref{eq:W_tested} and moving all the terms containing $\Phi$ to the right-hand side, we obtain, for every $k \geq 0$ and for every $\Phi \in C^{\infty}_c([0,T))$,
\begin{equation}\label{eq:W_distributional}
- \int_0^T \Phi'(t) \, W_R(t) \dt = \Phi(0) \, W_{0,R} + \int_0^T \Phi(t) \, g(t) \dt,
\end{equation}
where
\begin{equation*}
    \begin{split}
        g(t) & \coloneqq k \alpha(t) \, m^{(k-1)}_R(t) + k \big( (k+1) \gamma(t) - \zeta(t) \big) m^{(k)}_R(t)\\
        &\quad - \big[(1 + R^k) \big( \zeta(t) R - \alpha(t) \big)^- + k \gamma(t) R^{k+1} \big] \fr(t,R) .
    \end{split}
\end{equation*}
Since $m^{(k-1)}_R, m^{(k)}_R \in L^\infty(0,T)$, the coefficients belong to $L^\infty(0,T)$, and $\fr(\cdot,R) \in L^2(0,T)$, we have $g \in L^2(0,T)$.
Thus, choosing first $\Phi \in C^\infty_c((0,T))$ and then $\Phi$ with $\Phi(0) \neq 0$ in \eqref{eq:W_distributional}, we deduce that $W_R \in H^1(0,T)$, $g$ is the distributional derivative of $W_R$, and $W_R(0) = W_{0,R}$. In particular,
\begin{equation*}
    W_R(t) = W_{0,R} + \int_0^t g(s) \ds
\end{equation*}
 for a.e. $t \in (0,T)$. Moreover, $g$ can be estimated as follows:
 \begin{equation*}
     \begin{split}
         g(t) &\leq k \alpha(t) \, m^{(k-1)}_R(t) + k \big( (k+1) \gamma(t) - \zeta(t) \big) m^{(k)}_R(t)\\
         & \leq k \norm{\alpha}_{L^{\infty}(0,T)} W_R(t) + k \big( (k+1) \|\gamma\|_{L^\infty(0,T)} + \|\zeta^-\|_{L^\infty(0,T)} \big) W_R(t) = C_k W_R(t),
     \end{split}
 \end{equation*}
 where we have used that $m_R^{(j)}(t) \leq W_R(t)$ for every $j=0, \dots, k$ to handle the first two terms and that the third term is nonpositive. Notice that the constant $C_k$ vanishes if $k=0$. Thus, we have
 \begin{equation*}
     0 \leq W_R(t) \leq W_{0,R} + C_k\int_0^t W_R(s) \ds,
 \end{equation*}
 and, by the Gronwall inequality,
 \begin{equation*}
      0 \leq W_R(t) \leq W_{0,R}e^{C_k t}.
 \end{equation*}
By the definition of  $W_R$ and the bound \eqref{eq:W0R_bound} on $W_{0,R}$, we have proven the following a priori estimate uniform in $R$
\begin{equation}\label{eq:moments_R_estimate}
   \begin{split}
        0 \leq \int_0^R (1 + x^k) \fr(t,x) \dx  \leq \big( \|f_0\|_{L^1(0,+\infty)} + \|x^k f_0\|_{L^1(0,+\infty)}\big)e^{C_k t},
   \end{split}
\end{equation}
for a.e. $t \in (0,T)$.\\

\noindent \textit{Step 2: Passage to the limit as $R \to +\infty$.}
Fix $\overline{R}>0$ and, from now on, consider only $R \geq \overline{R}$. Since $\fr$ is nonnegative, enlarging the integration domain, we get
\begin{equation}\label{eq:moments_Rbar_estimate}
   \begin{split}
        0 \leq \int_0^{\overline{R}} (1 + x^k) \fr(t,x) \dx &\leq \int_0^R (1 + x^k) \fr(t,x) \dx\\
        &\leq \big( \|f_0\|_{L^1(0,+\infty)} + \|x^k f_0\|_{L^1(0,+\infty)}\big)e^{C_k t},
   \end{split}
\end{equation}
by the previous estimate \eqref{eq:moments_R_estimate}. Multiplying by $\Phi \in L^1(0,T)$, by the weak-$\ast$ convergence \eqref{eq:weaks_conv_R}, we have
\begin{equation*}
     \begin{split}
         &\lim_{R \to +\infty} \bigg(\int_0^T \Phi(t) \int_0^{+\infty} \big[(1 + x^k)\chi_{(0,\overline{R})}(x)\big] \big[\chi_{(0,R)}(x) \fr(t,x)\big] \dx \dt\bigg)\\
         &\quad = \int_0^T \Phi(t) \int_0^{+\infty} \big[(1 + x^k)\chi_{(0,\overline{R})}(x)\big] f(t,x) \dx \dt.
     \end{split}
\end{equation*}
Thus, by the inequality \eqref{eq:moments_Rbar_estimate}, for every $\Phi \in L^1(0,T)$ such that $\Phi \geq 0$, we have
\begin{equation*}
   \begin{split}
        0 &\leq \int_0^T\Phi(t)\int_0^{\overline{R}} (1 + x^k) f(t,x) \dx \dt\\
        &\leq \big( \|f_0\|_{L^1(0,+\infty)} + \|x^k f_0\|_{L^1(0,+\infty)}\big)\int_0^T \Phi(t)e^{C_k t} \dt,
   \end{split}
\end{equation*}
and therefore
\begin{equation*}
   \begin{split}
        0 &\leq \int_0^{\overline{R}} (1 + x^k) f(t,x) \dx \leq \big( \|f_0\|_{L^1(0,+\infty)} + \|x^k f_0\|_{L^1(0,+\infty)}\big) e^{C_k t}
   \end{split}
\end{equation*}
for a.e. $t \in (0,T)$. Passing to the limit as $\overline{R} \to +\infty$ exploiting the Monotone Convergence Theorem, we have shown that
\begin{equation}\label{eq:finite_moment_est}
   \|(1+x^k) f\|_{L^{\infty}(0,T;L^1(0,+\infty))} \leq \big(\|f_0\|_{L^1(0,+\infty)} + \|x^k f_0\|_{L^1(0,+\infty)}\big) e^{C_k T}.
\end{equation}

\noindent \textit{Step 3: General initial data.}
Now we drop the hypothesis of nonnegative $f_0$. As we have already done before, we write $f_0$ as the sum of its positive and negative parts, i.e., $f_0 = f_0^+ - f_0^-$. The functions $f_0^+$ and $f_0^-$ satisfy \ref{hyp:f0}, $f_0^\pm \geq 0$, and $(1 + x^k) f_0^\pm \in L^1(0,+\infty)$. Thus, denoting by $f_1$ and $f_2$ the corresponding (nonnegative) weak solutions of \eqref{eq:fp}, Steps 1 and 2 apply. Moreover, by the linearity of \eqref{eq:main_eq_weak} and the uniqueness of the weak solution, it follows that $f = f_1 - f_2$, hence $|f| \leq f_1 + f_2$, and \eqref{eq:finite_moment_est} applied to $f_1$ and $f_2$ gives
\begin{equation*}
    \int_0^{+\infty} (1 + x^k) |f(t,x)| \dx
    \leq e^{C_k t} \int_0^{+\infty} (1 + x^k) \big( f_0^+ + f_0^- \big) \dx
    = e^{C_k t} \int_0^{+\infty} (1 + x^k) |f_0| \dx .
\end{equation*}
For $k=0$, since $C_0 = 0$, this is the $L^1$ estimate in \eqref{eq:mass_cons}.\\

\noindent \textit{Step 4: The ODE system.} 
Let $\eta \in C^{\infty}_c([0,+\infty))$ be a cut-off function such that
\begin{equation*}
    0 \leq \eta \leq 1, \qquad \eta \equiv 1 \text{ on }[0,1], \qquad \eta \equiv 0 \text{ on }[2,+\infty),
\end{equation*}
and, for each $L \in \NN \setminus \{0\}$, define the rescaled cut-off function as
\begin{equation*}
    \eta_L(x) \coloneqq \eta\Big(\frac{x}{L}\Big).
\end{equation*}
Then, $\eta_L$ satisfies
\begin{enumerate}[label=\arabic*.]
    \item $0 \leq \eta_L \leq 1$ with $\eta_L \equiv 1$ on $[0,L]$, and $\eta_L \equiv 0$ on $[2L,+\infty)$;
    \item $\eta_L' \equiv 0$ on $[0,L] \cup [2L,+\infty)$ with
    \begin{equation*}
         \left| \eta_L'(x)\right| = \frac{1}{L}\left| \eta'\Big(\frac{x}{L}\Big)\right|\leq \frac{C}{L},
    \end{equation*}
    and, consequently, $|x \eta_L'(x)| \leq C$;
    \item similarly, $\eta_L'' \equiv 0$ on $[0,L] \cup [2L,+\infty)$ with
    \begin{equation*}
         \left| \eta_L''(x)\right| = \frac{1}{L^2}\left| \eta''\Big(\frac{x}{L}\Big)\right|\leq \frac{C}{L^2},
    \end{equation*}
    and $|x^2 \eta_L''(x)| \leq C$;
    \item $\eta_L(x) \to 1$, $\eta_L'(x) \to 0$, and $\eta_L''(x) \to 0$ for every $x \in [0,+\infty)$.
\end{enumerate}
Fix $j \in \{0, \dots, k\}$. We test equation \eqref{eq:main_eq_weak} with $\varphi(t,x) = \Phi(t)x^j\eta_L(x)$ for a fixed but arbitrary $\Phi \in C^{\infty}_c([0,T))$, obtaining:
\begin{equation*}
\small
    \begin{split}
        &-\int_0^T\Phi'(t)\int_0^{+\infty} x^jf(t,x)\eta_L(x)\dx\dt - \Phi(0)\int_0^{+\infty}x^jf_0(x)\eta_L(x) \dx\\
        &\quad= - \int_0^T\Phi(t)\int_0^{+\infty} \left[(\zeta(t)x -\alpha(t))f(t,x)\right]\left(j x^{j-1}\eta_L(x) + x^j \eta_L'(x)\right)\dx \dt\\
        &\quad \quad  - \int_0^T\Phi(t)\int_0^{+\infty} \left[\gamma(t)\partial_xf(t,x)\right]\left(j x^{j+1}\eta_L(x) + x^{j+2} \eta_L'(x)\right)\dx \dt\\
        &\quad = - \int_0^T\Phi(t)\int_0^{+\infty} \left[(\zeta(t)x -\alpha(t))f(t,x)\right]\left(j x^{j-1}\eta_L(x) + x^j \eta_L'(x)\right)\dx \dt\\
        &\quad \quad +\int_0^T\Phi(t)\int_0^{+\infty} \gamma(t) f(t,x)\left(j (j+1) x^j\eta_L(x) + 2(j+1)x^{j+1} \eta_L'(x) + x^{j+2} \eta_L''(x)\right)\dx \dt\\
        &\quad= - \int_0^T\Phi(t) \left(j \zeta(t) -j (j+1)\gamma(t)\right)\int_0^{+\infty} x^j f(t,x) \eta_L(x) \dx \dt\\
        &\quad \quad  + \int_0^T\Phi(t) j \alpha(t)\int_0^{+\infty} f(t,x) x^{j-1}\eta_L(x) \dx\dt\\
        &\quad \quad -\int_0^T\Phi(t)\bigg\{\int_0^{+\infty} \left[\big((\zeta(t) - 2(j+1) \gamma(t))x -\alpha(t)\big)\eta_L'(x) -\gamma(t)x^2 \eta_L''(x)\right]x^jf(t,x)\dx \bigg\}\dt,
    \end{split}
\end{equation*}
where we have integrated by parts with respect to $x$ in the $\gamma$-term and the boundary terms vanish: at $+\infty$ because $\eta_L$ has compact support, and at $x=0$ because $x f(t,\cdot)$ is continuous on $[0,+\infty)$ and vanishes at $x=0$. Indeed, for a.e. $t$, $\partial_x(xf) = f + x\partial_x f \in L^2(0,+\infty)$, so that $xf(t,\cdot) \in H^1(0,1) \hookrightarrow C^0([0,1])$, and $xf(t,0) \neq 0$ would contradict $f(t,\cdot) \in L^2(0,1)$. Since $x^i f\in L^1(0,T; L^1(0,+\infty))$ for every $i=0, \dots, k$, we apply the dominated convergence theorem and pass to the limit as $L \to +\infty $. We obtain:  
\begin{equation*}
    \begin{split}
        &-\int_0^T \Phi'(t) m^{(j)}(t) \dt - \Phi(0) m_0^{(j)}\\
        &\quad = \int_0^T \Phi(t) \left[\left( j (j+1)\gamma(t) - j \zeta(t)\right)m^{(j)}(t) + j\alpha(t)m^{(j-1)}(t)\right]\dt
    \end{split}
\end{equation*}
for every $\Phi \in C^{\infty}_c([0,T))$. Thus, $m^{(j)}$ is the unique solution of \eqref{eq:ode_moments} and, in particular, it belongs to $W^{1,\infty}(0,T)$. In particular, for $j=0$ we obtain the conservation of mass in \eqref{eq:mass_cons}.\\

\section{The nonlinear system} \label{sec:nonlinear_fp}
We assume that
\begin{enumerate}[label=\rm{(L\arabic*)}]
    \item \label{hyp:MFo_constants} the coefficients $\sigma_J, \beta_J$, for $J \in \{N, D, M, C\}$, and $\gamma_M, \gamma_C$ belong to $L^\infty(0,T)$ and satisfy, for a.e. $t \in (0,T)$,
    \begin{equation*}
        \sigma_N(t),\ \sigma_D(t),\ \sigma_M(t),\ \sigma_C(t) \geq \underline{\sigma} > 0, \qquad \beta_N(t),\ \beta_D(t),\ \gamma_M(t),\ \gamma_C(t) \geq 0,
    \end{equation*}
    for some constant $\underline{\sigma}$;
    \item \label{hyp:MFo_f0} for every $J \in \{N, D, M, C\}$, the initial datum $f_{J,0}$ has the regularity
    \begin{equation*}
         f_{J,0} \in L^2(0,+\infty), \qquad x f_{J,0} \in L^1(0,+\infty),
    \end{equation*}
    and satisfies
    \begin{equation*}
        f_{J,0} \geq 0, \qquad \int_0^{+\infty} f_{J,0}(x) \dx = 1.
    \end{equation*}
\end{enumerate}
\begin{remark}
    Hypothesis \ref{hyp:MFo_constants} is used in \zcref{lemma:ode_nlsystem} to guarantee that the first moments stay positive and bounded, and then to ensure that the coefficients of each equation in \eqref{eq:MFo} satisfy \ref{hyp:coeff}. No sign condition is needed on $\beta_M$ and $\beta_C$. In particular, \ref{hyp:MFo_constants} includes the constant coefficients of \cite{Lorenzi_Tettamanti_Zanella_25}, as well as the modification $\beta_C + \nu$ proposed in \cite[Sect.~5]{Lorenzi_Tettamanti_Zanella_25}, with a constant parameter $\nu \geq 0$, which our analysis allows to depend on time, i.e., $\nu \in L^\infty(0,T)$. For simplicity of notation, in what follows we do not indicate the dependence of the coefficients on $t$.
    Hypothesis \ref{hyp:MFo_f0} states that each $f_{J,0}$ is a probability density with finite first moment, in agreement with \eqref{eq:unit_mass}. In particular, since $f_{J,0} \geq 0$ does not vanish identically, the initial first moments are strictly positive, i.e., $m_{J,0}^{(1)} > 0$ for every $J \in \{N, D, M, C\}$. 
\end{remark}
The notion of weak solution for \eqref{eq:MFo}--\eqref{eq:MFoIC} naturally extends \zcref{definition:weak_sol}: each component is required to satisfy the weak formulation of a problem of the type \eqref{eq:fp}, whose coefficients depend on the first moments of the solution. For this reason, we also require $x f_J \in L^\infty(0,T;L^1(0,+\infty))$, so that the first moments $m_J^{(1)}$ are well defined and bounded in time, and hence the coefficients of each equation belong to $L^\infty(0,T)$.

\begin{definition}[Weak solution] \label{definition:weak_sol_full}
A quadruple $(f_N, f_D, f_M, f_C)$ with the regularity, for each $J \in \{N,D,M,C\}$,
\begin{gather*}
    f_J \in L^\infty(0,T;L^2(0,+\infty)),\\
    x\,\partial_x f_J \in L^2(0,T;L^2(0,+\infty)),\\
    x f_J \in L^{\infty}(0,T;L^1(0,+\infty))
\end{gather*}
is said to be a weak solution of \eqref{eq:MFo}--\eqref{eq:MFoIC} if, for every test function $\varphi \in C^\infty_c\big([0,T)\times[0,+\infty)\big)$, the
following identities hold:
\begin{subequations} \label{eq:weak_MFo}
\footnotesize%
\allowdisplaybreaks
    \begin{align}
        &\begin{aligned} \label{eq:weak_MFo_N}
            &\int_0^T\int_0^{+\infty} \Big[\big((\beta_N+\sigma_N^2)\,m_C^{(1)}(t)\,x - \beta_D\,m_M^{(1)}(t)\,m_D^{(1)}(t)\big) f_N
            + \frac{\sigma_N^2}{2}\,m_C^{(1)}(t)\,x^2\,\partial_x f_N\Big]\partial_x\varphi
            \dx \dt \\
            &\quad = \int_0^T\int_0^{+\infty} f_N\, \partial_t\varphi \dx \dt + \int_0^{+\infty} f_{N,0}\,\varphi(0,\cdot)\,\dx,
        \end{aligned}\\
        &\begin{aligned} \label{eq:weak_MFo_D}
            &\int_0^T\int_0^{+\infty}
            \Big[\big((\beta_D+\sigma_D^2)\,m_M^{(1)}(t)\,x - \beta_N\,m_N^{(1)}(t)\,m_C^{(1)}(t)\big) f_D
            + \frac{\sigma_D^2}{2}\,m_M^{(1)}(t)\,x^2\,\partial_x f_D\Big]\partial_x\varphi
            \dx \dt\\
            &\quad= \int_0^T\int_0^{+\infty} f_D\, \partial_t\varphi \dx \dt + \int_0^{+\infty} f_{D,0}\,\varphi(0,\cdot)\,\dx, 
        \end{aligned}\\
        &\begin{aligned} \label{eq:weak_MFo_M}
            &\int_0^T\int_0^{+\infty}
            \Big[\big((\beta_M+\sigma_M^2)\,x - \gamma_M\,m_D^{(1)}(t)\big) f_M
            + \frac{\sigma_M^2}{2}\,x^2\,\partial_x f_M\Big]\partial_x\varphi
            \dx \dt \\
            &\quad= \int_0^T\int_0^{+\infty} f_M\, \partial_t\varphi \dx \dt + \int_0^{+\infty} f_{M,0}\,\varphi(0,\cdot)\,\dx, 
        \end{aligned}\\
        &\begin{aligned} \label{eq:weak_MFo_C}
            &\int_0^T\int_0^{+\infty}
            \Big[\big((\beta_C+\sigma_C^2)\,x - \gamma_C\,m_M^{(1)}(t)\big) f_C
            + \frac{\sigma_C^2}{2}\,x^2\,\partial_x f_C\Big]\partial_x\varphi
            \dx \dt\\
            &\quad= \int_0^T\int_0^{+\infty} f_C\, \partial_t\varphi \dx \dt + \int_0^{+\infty} f_{C,0}\,\varphi(0,\cdot)\,\dx,
        \end{aligned}
    \end{align}
\end{subequations}
where $m_J^{(1)}$ denotes the first moment of $f_J$, defined by \eqref{eq:mean_def}.
\end{definition}

\noindent Our main result states that \eqref{eq:MFo}--\eqref{eq:MFoIC} is well posed in this sense, and that its weak solution has the properties expected from the model: each component remains a probability density, and the first moments solve the ODE system \eqref{eq:mean_NDMC}--\eqref{eq:mean_NDMC_IC} obtained formally in \cite{Lorenzi_Tettamanti_Zanella_25}.

 \begin{thm}[Existence and uniqueness]\label{thm:wellposedness_full}
    Assume that hypotheses \ref{hyp:MFo_constants}--\ref{hyp:MFo_f0} hold. Then, there exists a unique weak solution $(f_N, f_D, f_M, f_C)$ of the initial-boundary value problem \eqref{eq:MFo}--\eqref{eq:MFoIC}. Moreover, for each $J \in \{N,D,M,C\}$, $f_J$ is nonnegative and preserves the initial mass, i.e., 
    \begin{equation*}
        f_J(t,x) \geq 0, \qquad \int_0^{+\infty} f_J(t,y) \dy = 1
    \end{equation*}
    for a.e. $(t,x) \in (0,T)\times(0,+\infty)$ and a.e. $t \in (0,T)$, respectively, and the first moments $(m_N^{(1)}, m_D^{(1)}, m_M^{(1)}, m_C^{(1)})$ belong to $W^{1,\infty}(0,T;\RR^4)$ and satisfy the ODE Cauchy problem \eqref{eq:mean_NDMC}--\eqref{eq:mean_NDMC_IC}.
\end{thm}

\noindent If, in addition, the initial data have finite second moments, then so does the solution, and the variances satisfy the ODE system \eqref{eq:var_NDMC}--\eqref{eq:var_NDMC_IC}.

\begin{lemma}[Variances]\label{lemma:var}
     Assume that hypotheses \ref{hyp:MFo_constants}--\ref{hyp:MFo_f0} hold and that $x^2 f_{J,0} \in L^1(0,+\infty)$ for every $J \in \{N,D,M,C\}$. Then, $x^2 f_J \in L^{\infty}(0,T;L^1(0,+\infty))$, the second moments $m_J^{(2)}$ belong to $W^{1,\infty}(0,T)$, and the variances $V_J$ satisfy the ODE Cauchy problem \eqref{eq:var_NDMC}--\eqref{eq:var_NDMC_IC}. 
\end{lemma}

\noindent The remaining part of this section is dedicated to the proofs of \zcref{thm:wellposedness_full} and \zcref{lemma:var}.
 
\subsection{Proof of \zcref{thm:wellposedness_full}}
\noindent \textbf{Existence of weak solutions.} First of all, for the reader's convenience, we summarize the results regarding the ODE system \eqref{eq:mean_NDMC}--\eqref{eq:mean_NDMC_IC} in the following lemma.
 
\begin{lemma}\label{lemma:ode_nlsystem}
    Assume \ref{hyp:MFo_constants} and $m_{J,0}^{(1)} > 0$ for every $J \in \{N,D,M,C\}$. There exists a unique solution of the Cauchy problem \eqref{eq:mean_NDMC}--\eqref{eq:mean_NDMC_IC}
    \begin{equation*}
        (m_N^{(1)}, m_D^{(1)}, m_M^{(1)}, m_C^{(1)}) \in W^{1,\infty}(0,T;\RR^4).
    \end{equation*}
    Moreover, for every $J \in \{N, D, M, C\}$ and every $t \in [0,T]$,
    \begin{equation*}
        0 < \underline{C}_0(T) \leq  m_J^{(1)}(t) \leq \overline{C}_0(T)
    \end{equation*}
    for some positive constants $\underline{C}_0(T) \leq \overline{C}_0(T)$.
\end{lemma}
 
\begin{proof}
    We denote by $F = (F_N, F_D, F_M, F_C) \colon (0,T) \times \RR^4 \to \RR^4$ the right-hand side of \eqref{eq:mean_NDMC}, i.e., for a.e. $t \in (0,T)$ and every $m = (m_N, m_D, m_M, m_C) \in \RR^4$,
    \begin{alignat*}{2}
        F_N(t,m) &\coloneqq -\beta_N(t) m_N m_C + \beta_D(t) m_M m_D, &\qquad F_M(t,m) &\coloneqq -\beta_M(t) m_M + \gamma_M(t) m_D,\\
        F_D(t,m) &\coloneqq -\beta_D(t) m_D m_M + \beta_N(t) m_N m_C, & F_C(t,m) &\coloneqq -\beta_C(t) m_C + \gamma_C(t) m_M.
    \end{alignat*}
    By \ref{hyp:MFo_constants}, $F$ is measurable in $t$ and, for every compact set $K \subset \RR^4$, there exists a constant $L_K$ such that $|F(t,m)| \leq L_K$ and $|F(t,m) - F(t,\tilde m)| \leq L_K |m - \tilde m|$ for every $m, \tilde m \in K$ and a.e. $t \in (0,T)$. Hence, $F$ satisfies the hypotheses of the Carath\'eodory existence and uniqueness theorem, which gives a unique maximal absolutely continuous solution, defined on an interval $[0,T_{\text{max}})$ with $T_{\text{max}} \leq T$, which satisfies \eqref{eq:mean_NDMC} a.e.\ and, if $T_{\text{max}} < T$, is unbounded on $[0,T_{\text{max}})$. Thus, to prove that $T=T_{\text{max}}$, it is enough to bound this solution by a constant independent of $T_{\text{max}}$.
    First, we prove that each $m_J^{(1)}$ is positive. For every $J \in \{N,D,M,C\}$, $m_J^{(1)}$ solves a.e.\ in $(0,T_{\text{max}})$ the linear equation $\difft m_J^{(1)} = -a_J m_J^{(1)} + b_J$, with
    \begin{alignat*}{4}
        a_N &\coloneqq \beta_N m_C^{(1)}, &\quad b_N &\coloneqq \beta_D m_M^{(1)} m_D^{(1)}, &\qquad a_D &\coloneqq \beta_D m_M^{(1)}, &\quad b_D &\coloneqq \beta_N m_N^{(1)} m_C^{(1)},\\
        a_M &\coloneqq \beta_M, & b_M &\coloneqq \gamma_M m_D^{(1)}, & a_C &\coloneqq \beta_C, & b_C &\coloneqq \gamma_C m_M^{(1)},
    \end{alignat*}
    where $a_J, b_J \in L^\infty(0,t)$ for every $t < T_{\text{max}}$. Therefore,
    \begin{equation}\label{eq:m1_integral_form}
        m_J^{(1)}(t) = e^{-\int_0^t a_J(s) \ds} m_{J,0}^{(1)} + \int_0^t e^{-\int_s^t a_J(r) \,\mathrm{d}r} \, b_J(s) \ds
    \end{equation}
    for every $t \in [0,T_{\text{max}})$. Let $\tau^* \coloneqq \sup\{t \in [0,T_{\text{max}}) : m_J^{(1)} \geq 0 \text{ on } [0,t] \text{ for every } J\}$, which is positive since $m_{J,0}^{(1)} > 0$ and the solution is continuous. On $[0,\tau^*)$, all the functions $b_J$ are nonnegative by \ref{hyp:MFo_constants}, so that \eqref{eq:m1_integral_form} gives $m_J^{(1)}(t) \geq e^{-\int_0^t a_J(s) \ds} m_{J,0}^{(1)} > 0$. If $\tau^* < T_{\text{max}}$, letting $t \to \tau^*$ in \eqref{eq:m1_integral_form} we get $m_J^{(1)}(\tau^*) \geq e^{-\int_0^{\tau^*} a_J(s) \ds} m_{J,0}^{(1)} > 0$ for every $J$; by continuity, all the $m_J^{(1)}$ would then be positive in a neighborhood of $\tau^*$, contradicting the definition of $\tau^*$. Hence, $\tau^* = T_{\text{max}}$ and $m_J^{(1)} > 0$ on $[0,T_{\text{max}})$ for every $J$.
    Then, we notice that, summing the equations \eqref{eq:mean_N} and \eqref{eq:mean_D},
    \begin{equation*}
        \difft  \big(m_N^{(1)}(t) + m_D^{(1)}(t) \big) = 0
    \end{equation*}
    for a.e. $t \in (0,T_{\text{max}})$; thus, for all $t \in [0,T_{\text{max}})$, it holds
    \begin{equation*}
        m_N^{(1)}(t) + m_D^{(1)}(t) = m_{N,0}^{(1)} + m_{D,0}^{(1)} \coloneqq C_1
    \end{equation*}
    where the constant $C_1$ does not depend on $T_{\text{max}}$. Hence,
    \begin{equation*}
        0 <  m_N^{(1)}(t), \,m_D^{(1)}(t) \leq  C_1
    \end{equation*}
    for all $t \in [0, T_{\text{max}})$. By \eqref{eq:m1_integral_form} with $J = M$, for every $t \in [0, T_{\text{max}})$,
    \begin{equation*}
        0 < m_{M,0}^{(1)} e^{-\norm{\beta_M}_{L^\infty(0,T)} T} \leq m_M^{(1)}(t) \leq e^{\norm{\beta_M}_{L^\infty(0,T)} T} \big( m_{M,0}^{(1)} + \norm{\gamma_M}_{L^\infty(0,T)} C_1 T \big) \coloneqq C_2(T).
    \end{equation*}
    Similarly, by \eqref{eq:m1_integral_form} with $J = C$, we have
    \begin{equation*}
        0 < m_{C,0}^{(1)} e^{-\norm{\beta_C}_{L^\infty(0,T)} T} \leq m_C^{(1)}(t) \leq e^{\norm{\beta_C}_{L^\infty(0,T)} T} \big( m_{C,0}^{(1)} + \norm{\gamma_C}_{L^\infty(0,T)} C_2(T)\, T \big) \coloneqq C_3(T).
    \end{equation*}
    In particular, since $C_1$, $C_2(T)$, and $C_3(T)$ do not depend on $T_{\text{max}}$, the solution is bounded on $[0,T_{\text{max}})$, and $T_{\text{max}} = T$. Moreover, $F(\cdot, m(\cdot))$ is bounded, so that the solution belongs to $W^{1,\infty}(0,T;\RR^4)$.
    Finally, by \eqref{eq:m1_integral_form} with $J = N$ and $J = D$, since $b_N, b_D \geq 0$,
    \begin{equation*}
        0 < m_{N,0}^{(1)}e^{-\norm{\beta_N}_{L^\infty(0,T)} C_3(T) T} \leq m_N^{(1)}(t), \qquad 0 < m_{D,0}^{(1)}e^{-\norm{\beta_D}_{L^\infty(0,T)} C_2(T) T} \leq m_D^{(1)}(t)
    \end{equation*}
    for every $t \in [0,T]$.
    The claim follows by choosing $\underline{C}_0(T)$ as the minimum of the four lower bounds above, and $\overline{C}_0(T) \coloneqq \max\{C_1, C_2(T), C_3(T)\}$.
\end{proof}
 
\noindent Let $(\bar{m}_N, \bar{m}_D, \bar{m}_M, \bar{m}_C)$ be the unique solution of the Cauchy problem \eqref{eq:mean_NDMC}--\eqref{eq:mean_NDMC_IC}, given by \zcref{lemma:ode_nlsystem}. Consider the system
 \begin{subequations} \label{eq:MFo_fixedmean}
    \footnotesize
    \begin{align}
        \dfrac{\partial}{\partial t} f_N(t,x) &= \dfrac{\partial}{\partial x}  \left[ \left((\beta_N + \sigma_N^2) \bar{m}_C(t) x - \beta_D \bar{m}_M(t)\bar{m}_D(t) \right)f_N(t,x)  + \dfrac{\sigma_N^2}{2}\bar{m}_C(t) x^2 \dfrac{\partial}{\partial x}f_N(t,x)\right], \label{eq:MFo_fixedmean_N}\\
        \dfrac{\partial}{\partial t} f_D(t,x) &=\dfrac{\partial}{\partial x} \left[ \left((\beta_D + \sigma^2_D) \bar{m}_M(t) x - \beta_N \bar{m}_N(t) \bar{m}_C(t)\right) f_D(t,x)+ \dfrac{\sigma_D^2}{2}\bar{m}_M(t)x^2 \dfrac{\partial}{\partial x} f_D(t,x)\right] , \label{eq:MFo_fixedmean_D}\\
        \dfrac{\partial}{\partial t} f_M(t,x) &= \dfrac{\partial}{\partial x} \left[ \left( (\beta_M + \sigma^2_M)x - \gamma_M \bar{m}_D(t)\right)f_M(t,x)+\dfrac{\sigma_M^2}{2}x^2\dfrac{\partial}{\partial x}f_M(t,x)\right] , \label{eq:MFo_fixedmeanM}\\
        \dfrac{\partial}{\partial t} f_C(t,x) &=\dfrac{\partial}{\partial x}\left[ \left((\beta_C + \sigma^2_C) x - \gamma_C \bar{m}_M(t)\right)f_C(t,x)+ \dfrac{\sigma_C^2}{2}x^2\dfrac{\partial}{\partial x}f_C(t,x)\right], \label{eq:MFo_fixedmean_C}
    \end{align}
\end{subequations}
with the corresponding no-flux boundary conditions and the usual initial conditions. Since the moments are now known functions, the equations \eqref{eq:MFo_fixedmean_N}--\eqref{eq:MFo_fixedmean_C} are decoupled and linear, of the same type as problem \eqref{eq:fp}. More precisely, by \ref{hyp:MFo_constants} and \zcref{lemma:ode_nlsystem}, for each equation the coefficients $\zeta, \alpha, \gamma$ are bounded measurable functions on $(0,T)$, with $\alpha \geq 0$ (as products of nonnegative coefficients and nonnegative moments) and
\begin{equation*}
    \gamma(t) \geq \underline{\gamma} \coloneqq \frac{1}{2}\, \underline{\sigma}^2 \min\{1, \underline{C}_0(T)\} > 0 \qquad \text{for a.e. } t \in (0,T).
\end{equation*}
Together with \ref{hyp:MFo_f0}, this shows that hypotheses \ref{hyp:f0}--\ref{hyp:coeff} hold for each equation. Thus, thanks to \zcref{thm:wellposedness} and \zcref{lemma:add_prop} (applied with $k=1$), there exists a weak solution $(f_N, f_D, f_M, f_C)$, with $f_J \geq 0$, $\int_0^{+\infty} f_J(t,x) \dx = 1$ for a.e. $t$, and $x f_J \in L^{\infty}(0,T;L^1(0,+\infty))$, with first moments $(m_N^{(1)}, m_D^{(1)}, m_M^{(1)}, m_C^{(1)})$ satisfying \eqref{eq:ode_moments} for $j=1$ and $m^{(0)} \equiv 1$, i.e. the Cauchy problem:
\begin{subequations}\label{eq:mean_NDMC_fixed}
    \begin{align}
        \difft m_N^{(1)}(t) =& -\beta_N m_N^{(1)}(t) \bar{m}_C(t)  + \beta_D \bar{m}_M(t) \bar{m}_D(t), \label{eq:mean_N_fixed}\\
        \difft m_D^{(1)}(t) =& -\beta_D m_D^{(1)}(t) \bar{m}_M(t)  + \beta_N \bar{m}_N(t) \bar{m}_C(t), \label{eq:mean_D_fixed}\\
        \difft m_M^{(1)}(t) =& -\beta_M m_M^{(1)}(t) + \gamma_M \bar{m}_D(t), \label{eq:mean_M_fixed}\\
        \difft m_C^{(1)}(t) =& -\beta_C m_C^{(1)}(t)  + \gamma_C \bar{m}_M(t), \label{eq:mean_C_fixed}
    \end{align}
\end{subequations}
with the initial conditions
\begin{equation}\label{eq:mean_NDMC_IC_fixed}
    m_N^{(1)}(0) = m_{N,0}^{(1)}, \quad m_D^{(1)}(0) = m_{D,0}^{(1)}, \quad m_M^{(1)}(0) = m_{M,0}^{(1)}, \quad m_C^{(1)}(0) = m_{C,0}^{(1)}.
\end{equation}
Taking the difference between this system and system \eqref{eq:mean_NDMC} satisfied by $(\bar{m}_N, \bar{m}_D, \bar{m}_M, \bar{m}_C)$ we obtain:
\begin{subequations}\label{eq:mean_NDMC_diff}
    \begin{align}
        \difft (m_N^{(1)}(t) - \bar{m}_N(t)) =& -\beta_N (m_N^{(1)}(t) - \bar{m}_N(t))\bar{m}_C(t), \label{eq:mean_N_diff}\\
        \difft (m_D^{(1)}(t) - \bar{m}_D(t)) =& -\beta_D (m_D^{(1)}(t) - \bar{m}_D(t)) \bar{m}_M(t) , \label{eq:mean_D_diff}\\
        \difft (m_M^{(1)}(t) - \bar{m}_M(t)) =& -\beta_M (m_M^{(1)}(t) - \bar{m}_M(t)), \label{eq:mean_M_diff}\\
        \difft (m_C^{(1)}(t) - \bar{m}_C(t)) =& -\beta_C (m_C^{(1)}(t) - \bar{m}_C(t)) \label{eq:mean_C_diff}
    \end{align}
\end{subequations}
with
   \begin{equation}\label{eq:mean_NDMC_IC_diff}
    \begin{split}
        m_N^{(1)}(0) - \bar{m}_N(0) = 0,& \quad m_D^{(1)}(0) - \bar{m}_D(0) = 0,\\
        m_M^{(1)}(0) - \bar{m}_M(0) = 0,& \quad m_C^{(1)}(0) - \bar{m}_C(0) = 0.
    \end{split}
\end{equation}
Thus, $m_J^{(1)} - \bar{m}_J \equiv 0$ for all $J \in \{N, D, M, C\}$. Substituting $\bar{m}_J$ with $m_J^{(1)}$---which we recall is the first moment of $f_J$---in the system \eqref{eq:MFo_fixedmean}, we find a solution of the original system, which is a weak solution in the sense of \zcref{definition:weak_sol_full}.\\

\noindent \textbf{Every weak solution has first moments satisfying \eqref{eq:mean_NDMC}--\eqref{eq:mean_NDMC_IC}.} Let $(f_N, f_D, f_M, f_C)$ be an arbitrary weak solution of \eqref{eq:MFo}--\eqref{eq:MFoIC} having first moments given by $(m_N^{(1)}, m_D^{(1)}, m_M^{(1)}, m_C^{(1)})$. We aim to prove that the latter must coincide with the unique
solution of the Cauchy problem \eqref{eq:mean_NDMC}--\eqref{eq:mean_NDMC_IC}. To prove it, we cannot directly apply \zcref{lemma:add_prop}, since we do not know a priori that the coefficients of each equation satisfy \ref{hyp:coeff} (for instance, that $m_C^{(1)}$ is bounded away from zero). However, Step 4 of the proof of \zcref{lemma:add_prop} uses neither hypothesis \ref{hyp:coeff} nor the sign of $f$: it only requires $\zeta, \alpha, \gamma \in L^{\infty}(0,T)$ and that $f$ is a weak solution of \eqref{eq:fp} with $x^i f \in L^1((0,T)\times(0,+\infty))$ for $i = 0, \dots, k$. By \zcref{definition:weak_sol_full}, for every $J$ we have $m_J^{(1)} \in L^{\infty}(0,T)$ and, for a.e. $t \in (0,T)$,
\begin{equation*}
    \int_0^{+\infty} |f_J(t,x)| \dx \leq \|f_J(t,\cdot)\|_{L^2(0,1)} + \int_1^{+\infty} x |f_J(t,x)| \dx,
\end{equation*}
so that also $f_J \in L^{\infty}(0,T;L^1(0,+\infty))$. Hence, Step 4 of the proof of \zcref{lemma:add_prop} applies to each equation with $k = 1$: for $j = 0$ it gives $\int_0^{+\infty} f_J(t,x) \dx = \int_0^{+\infty} f_{J,0} \dx = 1$ for a.e. $t$, and for $j=1$ it gives the ODEs below.
Looking at \eqref{eq:weak_MFo_C}, we notice that $f_C$ is a weak solution of \eqref{eq:fp} with $f_0 = f_{C,0}$ satisfying \ref{hyp:f0}, and coefficients
\begin{equation*}
    \zeta(t) = \beta_C + \sigma_C^2, \qquad
    \alpha(t) = \gamma_C\, m_M^{(1)}(t), \qquad
    \gamma(t) = \frac{\sigma_C^2}{2},
\end{equation*}
belonging to $L^{\infty}(0,T)$. Thus, by Step 4 of the proof of \zcref{lemma:add_prop}, $m_C^{(1)}$ belongs to $W^{1,\infty}(0,T)$ and is a solution of the Cauchy problem
\begin{equation*}
    \begin{split}
        \frac{\mathrm{d}}{\mathrm{d}t} m_C^{(1)}(t) &= \big(2\gamma(t) - \zeta(t)\big) m_C^{(1)}(t) + \alpha(t) = -\beta_C\, m_C^{(1)}(t) + \gamma_C\, m_M^{(1)}(t), \\
        m_C^{(1)}(0) &= m_{C,0}^{(1)}.
    \end{split}
\end{equation*}
Turning to \eqref{eq:weak_MFo_N}, $f_N$ is a weak solution of \eqref{eq:fp} with
$f_0 = f_{N,0}$ and
\begin{equation*}
    \zeta(t) = (\beta_N + \sigma_N^2)\, m_C^{(1)}(t), \qquad
    \alpha(t) = \beta_D\, m_M^{(1)}(t)\, m_D^{(1)}(t), \qquad
    \gamma(t) = \frac{\sigma_N^2}{2}\, m_C^{(1)}(t).
\end{equation*}
Exploiting again Step 4 of the proof of \zcref{lemma:add_prop}, $m_N^{(1)}$ solves
\begin{equation*}
    \begin{split}
        \frac{\mathrm{d}}{\mathrm{d}t} m_N^{(1)}(t) &= \big(2\gamma(t) - \zeta(t)\big) m_N^{(1)}(t) + \alpha(t)
        = -\beta_N\, m_N^{(1)}(t)\, m_C^{(1)}(t) + \beta_D\, m_M^{(1)}(t)\, m_D^{(1)}(t), \\
        m_N^{(1)}(0) &= m_{N,0}^{(1)}.
    \end{split}
\end{equation*}
The exact same argument can be applied first to equation \eqref{eq:weak_MFo_M} and then to \eqref{eq:weak_MFo_D}. Therefore, $(m_N^{(1)}, m_D^{(1)}, m_M^{(1)}, m_C^{(1)}) \in W^{1,\infty}(0,T;\RR^4)$ solves the Cauchy problem \eqref{eq:mean_NDMC}--\eqref{eq:mean_NDMC_IC}, whose solution is unique by \zcref{lemma:ode_nlsystem}.\\

\noindent \textbf{Uniqueness and properties.} Once the first moments are identified by the solution of  \eqref{eq:mean_NDMC}--\eqref{eq:mean_NDMC_IC}, the coefficients of each equation of \eqref{eq:MFo} are known functions of time satisfying the hypothesis \ref{hyp:coeff} by \zcref{lemma:ode_nlsystem}, as shown in the existence part, so each component solves a linear problem of the type \eqref{eq:fp}. Thus, uniqueness and all the properties listed in the statement concerning the solution and its first moments follow from \zcref{thm:wellposedness} and \zcref{lemma:add_prop}.

\subsection{Proof of \zcref{lemma:var}}
By hypothesis, $x^2 f_{J,0} \in L^1(0,+\infty)$ for every $J \in \{N,D,M,C\}$. Applying \zcref{lemma:add_prop} with $k=2$ to each component, we get $x^2 f_J \in L^{\infty}(0,T;L^1(0,+\infty))$, and the moments $m_J^{(1)}, m_J^{(2)} \in W^{1,\infty}(0,T)$ solve \eqref{eq:ode_moments} for $j = 1, 2$, with $m_J^{(0)} \equiv 1$. Denoting by $\zeta_J, \alpha_J, \gamma_J$ the coefficients of the equation for $f_J$, the variance $V_J = m_J^{(2)} - \big(m_J^{(1)}\big)^2$ belongs to $W^{1,\infty}(0,T)$ and satisfies, a.e. in $(0,T)$,
\begin{equation*}
    \begin{split}
        \difft V_J & =  \difft m_J^{(2)} - 2  m_J^{(1)} \difft m_J^{(1)}\\
        &= 2 \alpha_J m_J^{(1)} + 2 (3\gamma_J - \zeta_J) m_J^{(2)} - 2 m_J^{(1)} \Big[ \alpha_J + (2\gamma_J - \zeta_J) m_J^{(1)} \Big]\\
        &= 2 (3\gamma_J - \zeta_J) V_J + 2 \gamma_J \big(m_J^{(1)}\big)^2.
    \end{split}
\end{equation*}
For $J = N$, we have $\zeta_J = (\beta_N + \sigma_N^2) m_C^{(1)}$ and $\gamma_J = \sigma_N^2 m_C^{(1)}/2$, and the formula reduces to
\begin{equation*}
    \difft V_N = -(2\beta_N - \sigma_N^2) m_C^{(1)} V_N + \sigma_N^2 m_C^{(1)} \big(m_N^{(1)}\big)^2,
\end{equation*}
which is the first equation in \eqref{eq:var_NDMC}. The related initial condition \eqref{eq:var_NDMC_IC} follows from $m_J^{(j)}(0) = m_{J,0}^{(j)}$ for $j = 1, 2$. The other components can be handled in the same way.

\section{Conclusions}\label{sec:conclusions}
In this paper, we proved that the mean-field model \eqref{eq:MFo}--\eqref{eq:MFoIC} introduced in \cite{Lorenzi_Tettamanti_Zanella_25} is well-posed in a weak $L^2$ framework, also for time-dependent coefficients, and that the ODE systems \eqref{eq:mean_NDMC} and \eqref{eq:var_NDMC} for the first moments and the variances obtained in \cite{Lorenzi_Tettamanti_Zanella_25} are satisfied by its unique weak solution. We conclude by mentioning two possible directions for future work.
First, the long-time behavior of the solution has been investigated in \cite{Lorenzi_Tettamanti_Zanella_25}, where the quasi-equilibrium distributions are identified as inverse Gamma distributions, and convergence to equilibrium is shown in a family of homogeneous Sobolev norms of negative order, defined through the Fourier transform. It would be interesting to explore these questions within the present framework of weak solutions.
Second, since our analysis covers coefficients that are bounded functions of time, therapies might be included in the model, as discussed in \cite[Sect.~5]{Lorenzi_Tettamanti_Zanella_25}. This opens the way to optimal control problems at the level of the cohort. Cost functionals depending only on the macroscopically observable first moments and variances lead to optimal control problems constrained only by the ODE systems \eqref{eq:mean_NDMC} and \eqref{eq:var_NDMC}. In contrast, cost functionals that include terms depending on the whole distribution, such as the fraction $\int_0^\theta f_N(t,x)\dx$ of patients whose density of normal cells at time $t$ lies below a critical threshold $\theta > 0$, require the Fokker--Planck description. In this more challenging case, the derivation of first-order optimality conditions would require the analysis of the adjoint problem, a degenerate backward equation, in a low-regularity setting.

\section*{Declaration of generative AI use}
The authors used Claude (Anthropic) models (up to Opus 5.5) for proofreading and language editing, for double-checking selected computations, and to suggest the uniqueness proof for the linear Fokker--Planck equation \eqref{eq:fp} (cf. \zcref{thm:wellposedness}).
The authors reviewed all AI-generated suggestions and take full responsibility for the content and correctness of this paper.

\section*{Acknowledgments}
The authors gratefully acknowledge partial support from the Next Generation EU Project No.~P2022Z7ZAJ (A Unitary Mathematical Framework for Modelling Muscular Dystrophies). 
G.C. is funded by the Deutsche Forschungsgemeinschaft (DFG, German Research Foundation) under Germany's Excellence Strategy – The Berlin Mathematics Research Center MATH+ (EXC-2046/2, project ID: 390685689).
G.C., P.C., and E.R. are members of GNAMPA (Gruppo Nazionale per l’Analisi Matematica, la Probabilità e le loro Applicazioni), and M.Z. is a member of GNFM (Gruppo Nazionale per la Fisica Matematica), both part of INdAM (Istituto Nazionale di Alta Matematica).

\printbibliography

@book{emery,
    title     = {Duchenne Muscular Dystrophy},
    author    = {Emery, Alan E. H. and Muntoni, Francesco and Quinlivan, Rosaline C. M.},
    edition   = {4},
    series    = {Oxford Monographs on Medical Genetics},
    number    = {67},
    publisher = {Oxford University Press},
    address   = {Oxford},
    year      = {2015},
    isbn      = {978-0-19-968148-8},
}

@article{DGTMA,
    title    = {Duchenne muscular dystrophy},
    author   = {Duan, Dongsheng and Goemans, Nathalie and Takeda, Shin'ichi and Mercuri, Eugenio and Aartsma-Rus, Annemieke},
    journal  = {Nat. Rev. Dis. Primers},
    fjournal = {Nature Reviews Disease Primers},
    year     = {2021},
    volume   = {7},
    number   = {1},
    pages    = {13},
    doi      = {10.1038/s41572-021-00248-3},
}

@article{MercMu,
    author   = {Mercuri, Eugenio and Muntoni, Francesco},
    title    = {Muscular dystrophies},
    journal  = {Lancet},
    fjournal = {The Lancet},
    volume   = {381},
    number   = {9869},
    year     = {2013},
    pages    = {845--860},
    doi      = {10.1016/S0140-6736(12)61897-2},
}

@article{emery2,
    title    = {The muscular dystrophies},
    author   = {Emery, Alan E. H.},
    journal  = {Lancet},
    fjournal = {The Lancet},
    volume   = {359},
    number   = {9307},
    year     = {2002},
    doi      = {10.1016/S0140-6736(02)07815-7},
    pages    = {687--695},
}

@article{TVMTF,
    author   = {Tripodi, Luana and Villa, Chiara and Molinaro, Davide and Torrente, Yvan and Farini, Andrea},
    title    = {The immune system in {D}uchenne muscular dystrophy pathogenesis},
    journal  = {Biomedicines},
    fjournal = {Biomedicines},
    year     = {2021},
    volume   = {9},
    number   = {10},
    pages    = {1447},
    doi      = {10.3390/biomedicines9101447},
}

@article{HCG,
    author   = {Houston, Matthew T. and Cameron, Amanda N. and Gutierrez, Juan B.},
    title    = {A review of mathematical models for muscular dystrophy: a systems biology approach},
    journal  = {PLoS Curr.},
    fjournal = {PLOS Currents Muscular Dystrophy},
    year     = {2018},
    doi      = {10.1371/currents.md.6af74d0cec0834554dac78f0045cfded},
}

@article{DAC,
    author   = {Dell'Acqua, Guido and Castiglione, Filippo},
    title    = {Stability and phase transitions in a mathematical model of {D}uchenne muscular dystrophy},
    journal  = {J. Theoret. Biol.},
    fjournal = {Journal of Theoretical Biology},
    volume   = {260},
    number   = {2},
    pages    = {283--289},
    year     = {2009},
    doi      = {10.1016/j.jtbi.2009.05.037},
}

@article{Jarrah,
    author   = {Jarrah, Abdul Salam and Castiglione, Filippo and Evans, Nicholas P. and Grange, Robert W. and Laubenbacher, Reinhard},
    title    = {A mathematical model of skeletal muscle disease and immune response in the mdx mouse},
    journal  = {BioMed Res. Int.},
    fjournal = {BioMed Research International},
    year     = {2014},
    volume   = {2014},
    pages    = {871810},
    doi      = {10.1155/2014/871810},
}

@article {Lorenzi_Tettamanti_Zanella_25,
    AUTHOR = {Lorenzi, Tommaso and Tettamanti, Horacio and Zanella, Mattia},
     TITLE = {Kinetic and mean-field modeling of muscular dystrophies},
   JOURNAL = {Stud. Appl. Math.},
  FJOURNAL = {Studies in Applied Mathematics},
    VOLUME = {157},
      YEAR = {2026},
    NUMBER = {4},
     PAGES = {Paper No. e70316},
      ISSN = {0022-2526,1467-9590},
   MRCLASS = {99-06},
  MRNUMBER = {5139732},
       DOI = {10.1111/sapm.70316},
       URL = {https://doi.org/10.1111/sapm.70316},
}

@article {Lebris_Lions_08,
    AUTHOR = {Le Bris, C. and Lions, P.-L.},
     TITLE = {Existence and uniqueness of solutions to {F}okker--{P}lanck
              type equations with irregular coefficients},
   JOURNAL = {Comm. Partial Differential Equations},
  FJOURNAL = {Communications in Partial Differential Equations},
    VOLUME = {33},
      YEAR = {2008},
    NUMBER = {7-9},
     PAGES = {1272--1317},
      ISSN = {0360-5302,1532-4133},
   MRCLASS = {35K20 (35B35 35B45 60H15 82C70)},
  MRNUMBER = {2450159},
MRREVIEWER = {C\'edric\ Villani},
       DOI = {10.1080/03605300801970952},
       URL = {https://doi.org/10.1080/03605300801970952},
}

@article {Feller_51,
    AUTHOR = {Feller, William},
     TITLE = {Two singular diffusion problems},
   JOURNAL = {Ann. of Math. (2)},
  FJOURNAL = {Annals of Mathematics. Second Series},
    VOLUME = {54},
      YEAR = {1951},
     PAGES = {173--182},
      ISSN = {0003-486X},
   MRCLASS = {36.0X},
  MRNUMBER = {54814},
MRREVIEWER = {M.\ Kac},
       DOI = {10.2307/1969318},
       URL = {https://doi.org/10.2307/1969318},
}

@article {Torregrossa_Toscani_18,
    AUTHOR = {Torregrossa, Marco and Toscani, Giuseppe},
     TITLE = {On a {F}okker--{P}lanck equation for wealth distribution},
   JOURNAL = {Kinet. Relat. Models},
  FJOURNAL = {Kinetic and Related Models},
    VOLUME = {11},
      YEAR = {2018},
    NUMBER = {2},
     PAGES = {337--355},
      ISSN = {1937-5093,1937-5077},
   MRCLASS = {91B15 (35Q84 82C31 91B80)},
  MRNUMBER = {3810830},
       DOI = {10.3934/krm.2018016},
       URL = {https://doi.org/10.3934/krm.2018016},
}

@book{brezis2011,
  author = {Br\'{e}zis, Ha\"im},
  isbn = {978-0-387-70913-0},
  mrclass = {35-01 (46-01 46E35 46N20 47F05)},
  mrnumber = {2759829},
  mrreviewer = {Vicen\c{t}iu D. R\u{a}dulescu},
  doi = {10.1007/978-0-387-70914-7},
  publisher = {Springer, New York},
  series = {Universitext},
  title = {Functional {A}nalysis, {S}obolev {S}paces and {P}artial {D}ifferential {E}quations},
  year = {2011},
}

@book {Dautray_Lions_92_vol5,
    AUTHOR = {Dautray, Robert and Lions, Jacques-Louis},
 MAINTITLE = {Mathematical Analysis and Numerical Methods for Science and
              Technology},
    VOLUME = {5},
     TITLE = {Evolution Problems {I}},
      NOTE = {With the collaboration of Michel Artola, Michel Cessenat and
              H\'el\`ene Lanchon,
              Translated from the French by Alan Craig},
 PUBLISHER = {Springer-Verlag, Berlin},
      YEAR = {1992},
      ISBN = {3-540-50205-X},
   MRCLASS = {00A05 (35-01 47-01)},
  MRNUMBER = {1156075},
       DOI = {10.1007/978-3-642-58090-1},
       URL = {https://doi.org/10.1007/978-3-642-58090-1},
}

@article {Cordier_Pareschi_Toscani_05,
    AUTHOR = {Cordier, Stephane and Pareschi, Lorenzo and Toscani, Giuseppe},
     TITLE = {On a kinetic model for a simple market economy},
   JOURNAL = {J. Stat. Phys.},
  FJOURNAL = {Journal of Statistical Physics},
    VOLUME = {120},
      YEAR = {2005},
    NUMBER = {1-2},
     PAGES = {253--277},
      ISSN = {0022-4715,1572-9613},
   MRCLASS = {91B24},
  MRNUMBER = {2165531},
       DOI = {10.1007/s10955-005-5456-0},
       URL = {https://doi.org/10.1007/s10955-005-5456-0},
}

@article {MR1842428,
    AUTHOR = {Arnold, Anton and Markowich, Peter and Toscani, Giuseppe and
              Unterreiter, Andreas},
     TITLE = {On convex {S}obolev inequalities and the rate of convergence
              to equilibrium for {F}okker--{P}lanck type equations},
   JOURNAL = {Comm. Partial Differential Equations},
  FJOURNAL = {Communications in Partial Differential Equations},
    VOLUME = {26},
      YEAR = {2001},
    NUMBER = {1-2},
     PAGES = {43--100},
      ISSN = {0360-5302,1532-4133},
   MRCLASS = {35K57 (35B40 82C35)},
  MRNUMBER = {1842428},
MRREVIEWER = {V.\ S.\ Rabinovich},
       DOI = {10.1081/PDE-100002246},
       URL = {https://doi.org/10.1081/PDE-100002246},
}

@article{PoucholClairambaultLorzTrelat2018,
    title    = {Asymptotic analysis and optimal control of an integro-differential system modelling healthy and cancer cells exposed to chemotherapy},
    journal  = {J. Math. Pures Appl. (9)},
    fjournal = {Journal de Math\'ematiques Pures et Appliqu\'ees. Neuvi\`eme S\'erie},
    volume   = {116},
    pages    = {268-308},
    year     = {2018},
    issn     = {0021-7824},
    doi      = {10.1016/j.matpur.2017.10.007},
    author   = {Camille Pouchol and Jean Clairambault and Alexander Lorz and Emmanuel Trélat},
}

@article{CarrilloRouxSolem2025,
    title    = {Well-posedness and stability of a stochastic neural field in the form of a partial differential equation},
    journal  = {J. Math. Pures Appl. (9)},
    fjournal = {Journal de Math\'ematiques Pures et Appliqu\'ees. Neuvi\`eme S\'erie},
    volume   = {193},
    pages    = {103623},
    year     = {2025},
    issn     = {0021-7824},
    doi      = {10.1016/j.matpur.2024.103623},
    url      = {https://www.sciencedirect.com/science/article/pii/S0021782424001211},
    author   = {José A. Carrillo and Pierre Roux and Susanne Solem},
}

@article{MirrahimiPerthame2015,
    title    = {Asymptotic analysis of a selection model with space},
    journal  = {J. Math. Pures Appl. (9)},
    fjournal = {Journal de Math\'ematiques Pures et Appliqu\'ees. Neuvi\`eme S\'erie},
    volume   = {104},
    number   = {6},
    pages    = {1108-1118},
    year     = {2015},
    issn     = {0021-7824},
    doi      = {10.1016/j.matpur.2015.07.006},
    url      = {https://www.sciencedirect.com/science/article/pii/S0021782415000902},
    author   = {Sepideh Mirrahimi and Benoît Perthame},
}

@article{BouinHendersonRyzhik2017,
    title    = {Super-linear spreading in local and non-local cane toads equations},
    journal  = {J. Math. Pures Appl. (9)},
    fjournal = {Journal de Math\'ematiques Pures et Appliqu\'ees. Neuvi\`eme S\'erie},
    volume   = {108},
    number   = {5},
    pages    = {724-750},
    year     = {2017},
    issn     = {0021-7824},
    doi      = {10.1016/j.matpur.2017.05.015},
    author   = {Emeric Bouin and Christopher Henderson and Lenya Ryzhik},
}

@article {desvillettes,
    AUTHOR = {Desvillettes, Laurent and Jabin, Pierre-Emmanuel and Mischler,
              St\'ephane and Raoul, Ga\"el},
     TITLE = {On selection dynamics for continuous structured populations},
   JOURNAL = {Commun. Math. Sci.},
  FJOURNAL = {Communications in Mathematical Sciences},
    VOLUME = {6},
      YEAR = {2008},
    NUMBER = {3},
     PAGES = {729--747},
      ISSN = {1539-6746,1945-0796},
   MRCLASS = {92D25 (45J05)},
  MRNUMBER = {2455473},
       DOI = {10.4310/cms.2008.v6.n3.a10},
       URL = {https://doi.org/10.4310/cms.2008.v6.n3.a10},
}

@article {lorenzi,
    AUTHOR = {Lorenzi, Tommaso and Chisholm, Rebecca H. and Desvillettes,
              Laurent and Hughes, Barry D.},
     TITLE = {Dissecting the dynamics of epigenetic changes in
              phenotype-structured populations exposed to fluctuating
              environments},
   JOURNAL = {J. Theoret. Biol.},
  FJOURNAL = {Journal of Theoretical Biology},
    VOLUME = {386},
      YEAR = {2015},
     PAGES = {166--176},
      ISSN = {0022-5193,1095-8541},
   MRCLASS = {92D25 (92D40)},
  MRNUMBER = {3412266},
       DOI = {10.1016/j.jtbi.2015.08.031},
       URL = {https://doi.org/10.1016/j.jtbi.2015.08.031},
}

@article{LI2019125,
    title    = {Quantitative stability estimates for {F}okker--{P}lanck equations},
    journal  = {J. Math. Pures Appl. (9)},
    fjournal = {Journal de Math\'ematiques Pures et Appliqu\'ees. Neuvi\`eme S\'erie},
    volume   = {122},
    pages    = {125-163},
    year     = {2019},
    issn     = {0021-7824},
    doi      = {10.1016/j.matpur.2018.08.003},
    author   = {Huaiqian Li and Dejun Luo},
}

@article {chalub,
    AUTHOR = {Chalub, Fabio A. C. C. and Souza, Max O.},
     TITLE = {A non-standard evolution problem arising in population
              genetics},
   JOURNAL = {Commun. Math. Sci.},
  FJOURNAL = {Communications in Mathematical Sciences},
    VOLUME = {7},
      YEAR = {2009},
    NUMBER = {2},
     PAGES = {489--502},
      ISSN = {1539-6746,1945-0796},
   MRCLASS = {92D15 (35K20 35K65)},
  MRNUMBER = {2536449},
       DOI = {10.4310/cms.2009.v7.n2.a11},
       URL = {https://doi.org/10.4310/cms.2009.v7.n2.a11},
}

@article{WeiLiu2013,
    author   = {Wei, Jinlong and Liu, Bin},
    title    = {{$L^p$}-solutions of {Fokker--Planck} equations},
    journal  = {Nonlinear Anal.},
    fjournal = {Nonlinear Analysis. Theory, Methods \& Applications},
    volume   = {85},
    pages    = {110--124},
    year     = {2013},
    doi      = {10.1016/j.na.2013.02.022},
}

@article{BOLLEY2010449,
    title    = {Phi-entropy inequalities for diffusion semigroups},
    journal  = {J. Math. Pures Appl. (9)},
    fjournal = {Journal de Math\'ematiques Pures et Appliqu\'ees. Neuvi\`eme S\'erie},
    volume   = {93},
    number   = {5},
    pages    = {449-473},
    year     = {2010},
    doi      = {10.1016/j.matpur.2010.02.004},
    issn     = {0021-7824},
    author   = {François Bolley and Ivan Gentil},
}

\end{document}